\documentclass[12pt, a4paper]{amsart}

\usepackage[utf8]{inputenc}
\usepackage{amsmath}
\usepackage{amssymb}
\usepackage{amsthm}
\usepackage{amsaddr}
\usepackage{enumitem}
\usepackage{tikz-cd}
\usepackage{geometry}
\usepackage{titlesec}
\usepackage{mwe}

\titleformat{\section}{\centering\scshape\mdseries}{\thesection.}{0.5em}{}
\titleformat{\subsection}[runin]{\normalfont\bfseries}{\thesubsection.}{0.5em}{}[. ]
\titlespacing{\subsection}{0pt}{1.5ex plus .2ex}{0.5ex plus .1ex}

\theoremstyle{definition}
\newtheorem{definition}{Definition}[section]
\newtheorem{example}{Example}[section]
\newtheorem{remark}{Remark}[section]

\newtheorem{question}{Question}[section]
\newtheorem{problem}{Problem}[section]
\newtheorem*{ml_theorem-proof}{Proof of theorem \ref{ml_theorem}}

\theoremstyle{plain}
\newtheorem{lemma}{Lemma}[section]
\newtheorem{theorem}{Theorem}[section]
\newtheorem{corollary}{Corollary}[section]
\newtheorem{proposition}{Proposition}[section]

\newcommand{\Fiber}{X \times_Z Y}
\newcommand{\FiberK}{X \times_{\mathbb{A}} Y}

\newcommand{\Affine}{\mathbb{A}}
\newcommand{\VV}{\mathbb{V}}
\newcommand{\ZZ}{\mathbb{Z}}
\newcommand{\KK}{\mathbb{K}}
\newcommand{\KKX}{\mathbb{K}[X]}
\newcommand{\FKX}{\mathbb{K}(X)}
\newcommand{\Ga}{\mathbb{G}_a}

\newcommand{\Rf}{\mathcal{R}_f}

\newcommand{\Aut}{\operatorname{Aut}}
\newcommand{\SAut}{\operatorname{SAut}}
\newcommand{\Ker}{\operatorname{Ker}}

\newcommand{\LND}{\operatorname{LND}}
\newcommand{\LS}{\operatorname{LS}}

\newcommand{\Quot}{\operatorname{Quot}}
\newcommand{\Spec}{\operatorname{Spec}}
\newcommand{\ML}{\operatorname{ML}}
\newcommand{\FML}{\operatorname{FML}}
\newcommand{\Susp}{\operatorname{Susp}}
\newcommand{\Bisusp}{\operatorname{Bisusp}}
\newcommand{\codim}{\operatorname{codim}}
\newcommand{\rk}{\operatorname{rk}}
\newcommand{\reg}{\operatorname{reg}}
\newcommand{\sing}{\operatorname{sing}}
\newcommand{\sflex}{\operatorname{sflex}}
\newcommand{\RegY}{\operatorname{Reg}_X W}
\newcommand{\RegVf}{\operatorname{Reg}_X \mathbb{V}(f)}
\newcommand{\Kf}{\operatorname{K}(X, f)}
\newcommand{\Kg}{\operatorname{K}(Y, g)}

\title{\scshape\mdseries On flexibility and Makar-Limanov invariant of fiber product}
\author{\scshape\mdseries isaev roman}
\date{}
\subjclass[2020]{Primary 14J50, 14R20; \ Secondary 14R05, 13A50}
\keywords{flexibility, Makar-Limanov invariant, fiber product, suspension, trinomial variety, action of additive group, locally nilpotent derivation.}
\thanks{The work was supported by the Theoretical Physics and Mathematics Advancement Foundation "BASIS", project number 24-7-2-20-1.}

\begin{document}
\maketitle

\begin{quote}
\small
{\scshape\mdseries Abstract.} In this paper, we construct locally nilpotent derivations (LNDs) on fiber product $X \times_Z Y$ of affine varieties as extensions of LNDs on $X, Y$ and $Z$. We study corresponding $\mathbb{G}_a$-orbits, kernels of LNDs and present a formula for the field Makar-Limanov invariant $\operatorname{FML}(X \times_Z Y)$. Our results give simple sufficient conditions for generic flexibility of $X \times_{\mathbb{A}} Y$. We derive conditions for flexibility of $X \times_{\mathbb{A}} Y$ as well and further show that flexibility of $X \times \mathbb{A}$ and $Y$ implies flexibility of $X \times Y$. In the final section, we apply our results to $m$-suspensions and yield new results regarding generic flexibility of such varieties.
\end{quote}

\vspace{\baselineskip}

\section{Introduction}\label{sec_introduction}

Throughout this paper, all algebraic varieties are assumed to be affine, irreducible, and defined over an algebraically closed field $\KK$ of characteristic zero. By $\Ga$ we denote the additive group of $\KK$.

A subgroup $H$ of the automorphism group $\Aut(X)$ is \textit{algebraic} if it admits the structure of an algebraic group such that the natural map $H \times X \rightarrow X$ is a morphism. Algebraic subgroups of $\Aut(X)$ isomorphic to $\Ga$ are usually referred to as $\Ga$-subgroups. All $\Ga$-subgroups generate, as an abstract group, \textit{the special automorphism group} $\SAut(X) \subset \Aut(X)$. The action of $\SAut(X)$ on $X$ is closely tied to the notion of flexibility.

A regular point $x \in X$ is called \textit{flexible} if the tangent space $T_x X$ is spanned by the tangent vectors to the $\Ga$-orbits of $x$. A variety $X$ is flexible if every regular point of $X$ is flexible. The following theorem establishes a relationship between the flexibility of $X$ and the transitivity of the action of $\SAut(X)$.

\begin{theorem}
    \cite[Theorem 0.1]{Arzhantsev-flexible}.
    For an irreducible affine variety $X$ of dimension $\ge 2$, the following conditions are equivalent:
    \begin{enumerate}
        \item[(i)] the group $\SAut(X)$ acts transitively on $X_{\reg}$.
        \item[(ii)] the group $\SAut(X)$ acts infinitely transitively on $X_{\reg}$.
        \item[(iii)] $X$ is a flexible variety.
    \end{enumerate}
\end{theorem}

The literature abounds with examples of flexible varieties. In \cite{Arzhantsev-suspensions} it was proved that normal affine cones over flag varieties, non-degenerate affine toric varieties, and iterated suspensions over affine varieties are flexible. A criteria for a non-normal toric varieties to be flexible was given in \cite{Gaifullin-nonnormal-toric}. Various examples of flexible homogeneous spaces, almost homogeneous varieties and affine cones over projective varieties can be found in \cite{Arzhantsev-survey, Dubouloz-flexible-bundles, Gaifullin-flexible-horospherical, Perepechko-Pezzo-surfaces}. Some types of trinomial varieties are also flexible, as will be discussed later.

Now, we return to the paper \cite{Arzhantsev-flexible}, where the following proposition was proved.

\begin{proposition}\label{saut_action}
    \cite[Corollary 1.11]{Arzhantsev-flexible}.
    Consider the action of $\SAut(X)$ on $X$.
    \begin{enumerate}[label=\alph*)]
    \item A point $p \in X_{\reg}$ is flexible if and only if the orbit $\SAut(X).p$ is open.
    \item The open $\SAut(X)$-orbit, if it exists, is unique and contains all flexible points of $X_{\reg}$.
    \end{enumerate}
\end{proposition}

Hence the existence of at least one flexible point guarantees the existence of an open $\SAut(X)$-orbit. If $X$ admits an open $\SAut(X)$-orbit, then it is called \emph{generically flexible}. Every flexible variety is generically flexible, whereas the converse does not hold in general. To see this, one can consider a family of smooth Gizatullin surfaces. They are known to have a finite complement to the open $\SAut(X)$-orbit ( see \cite{Gizatullin}). Varieties whose complement contains a divisor were studied in \cite{Gaifullin-divisor}.

As we have seen, the flexibility is equivalent to the transitivity of the action of $\SAut(X)$ on the regular locus. Establishing such transitivity, however, may be technically challenging. In contrast, generic flexibility is often easier to prove and, moreover, admits a reformulation in terms of invariants.

Recall that a \textit{derivation} $D$ on the algebra of regular functions $\KK[X]$ is a linear map that satisfies the Leibniz rule $D(fg) = f Dg + g Df$ for all $f, g \in \KK[X]$. It is called a \textit{locally nilpotent derivation} (LND) if for every $f \in \KK[X]$ there exists $n \in \ZZ_{\geq 0}$ such that $D^n f = 0$. There is a one-to-one correspondence between LNDs of $\KK[X]$ and $\Ga$-subgroups of $\Aut(\KK[X])$. 

\begin{definition}
    The intersection of kernels of all LNDs on $X$ is called \textit{the Makar-Limanov invariant} of $X$ and is denoted by $\ML(X)$.
\end{definition}

$\ML(X)$ coincides with the subalgebra of regular $\SAut(X)$-invariants $\KK[X]^{\SAut(X)}$. Similarly, the \emph{field Makar-Limanov invariant} is defined as the subfield $\KK(X)^{\SAut(X)}$ of rational $\SAut(X)$-invariants and denoted by $\FML(X)$. In these terms, generic flexibility of $X$ is equivalent to $\FML(X) = \KK$ (see \cite[Proposition 5.1]{Arzhantsev-flexible}). However, $\ML(X)$ alone is not enough, since $X$ can be generically flexible and have $\ML(X) = \KK$, see \cite{Liendo}.

Besides providing a criterion for establishing (or disproving) generic flexibility, the invariants $\ML(X)$ and $\FML(X)$ are valuable tools for distinguishing non-isomorphic varieties. Let us remind that in \cite{Makar-Limanov} Makar-Limanov introduced the invariant to prove that the Koras–Russell cubic threefold $C = \{x + x^2y + z^2 + t^3 = 0\}$ is not isomorphic to $\Affine^3$. Namely, he showed that $\ML(C) = \KK[x]$ does not equal to $\ML(\Affine^3) = \KK$ (note that initially the invariant was denoted by $\operatorname{AK}(X)$). This result, generalized by Kaliman and Makar-Limanov in \cite{Kaliman-Makar-Limanov}, became vital in the proof of the Linearization Problem for $\KK^{\times}$-actions on $\Affine^3$.

In this paper, we study locally nilpotent derivation of fiber product $\Fiber$ and derive conditions under which $\Fiber$ is generically flexible or flexible. Namely, we consider the following classes of affine varieties:
\[
\text{Fiber products} \supset \text{Fiber products over} \, \mathbb{A} \supset m\text{-suspensions} \supset \text{trinomial hypersurfaces}.
\]
Let us briefly remind their definitions. By $\VV(J) \subseteq X$ we denote the set of common zeros of a subset $J \subseteq \KK[X]$.

\begin{definition}
    Let $f: X \rightarrow Z$ and $g: Y \rightarrow Z$ be morphisms of affine varieties $X, Y$ and $Z$. Assume $Z$ is embedded in the affine space $\Affine^m$, and coordinate functions of $f$ and $g$ are denoted by $f_1, \dots, f_m$ and $g_1, \dots, g_m$ respectively. Then the fiber product $\Fiber$ is defined by
    \[
    \VV(g(y) - f(x)) = \VV(g_i(y) - f_i(x) \mid i = 1, \dots, m) \subseteq X \times Y.
    \]
\end{definition}

$m$-suspensions were introduced by Gaifullin in \cite{Danielewski} as generalization of suspensions in \cite{Arzhantsev-suspensions}.

\begin{definition}
    Fix a positive integer $m$. Let $f \in \KK[X] \setminus \KK$, and let $k_1, \dots, k_m$ be positive integers. Define the affine algebraic variety
    \[
    Y = \Susp(X, f, k_1, \dots, k_m) = \VV(y_1^{k_1} y_2^{k_2} \dots y_m^{k_m} - f(x)) \subset X \times \Affine^m,
    \]
    called the \emph{$m$-suspension} over $X$ with weights $k_1, \dots, k_m$.
\end{definition}

With this definition, suspensions correspond to the case of $m = 2$ and $k_1 = k_2 = 1$. Flexibility of suspensions over flexible varieties was established in \cite{Arzhantsev-suspensions} and caused an interest to this construction. However, until now, flexibility of $m$-suspensions has not been proved in other cases.

\begin{definition}
    Fix an integer $k \geq 2$, a non-negative integer $n_0$, and positive integers $n_1$ and $n_2$. Consider the algebra in the variables $T_{ij}, 0 \leq i \leq 2, 1 \leq j \leq n_i$. For each $i$, fix a tuple $l_i = (l_{i1}, \dots, l_{in_i})$ of positive integers and define the monomial
\[
T_i^{l_i} = T_{i1}^{l_{i1}} \dots T_{in_i}^{l_{in_i}}.
\]
Here, if $n_0 = 0$, then $T_0^{l_0} = 1$. Under such notation, trinomial hypersurface is defined as follows
    \[
    \VV(T_0^{l_0} + T_1^{l_1} + T_2^{l_2} = 0).
    \]
\end{definition}

Flexibility of trinomial hypersurfaces were thoroughly investigated in \cite{Gaifullin-suspensions}. Generalization of trinomial hypersurfaces gives us trinomial varieties that belong to the class of iterated $m$-suspensions. Flexibility of three types of trinomial varieties was proved in \cite{Flexibility_Trinomials}.

Let us now give a brief overview of this paper.

In the section \ref{sec_fiber_product}, we adopt the commuting LND construction (see lemma \ref{lemma_c_construction} or \cite[Lemma 3.2]{Gaifullin-Dasgupta}) to fiber products. This allows us to construct LNDs on $\Fiber$ as a linear combination $F(y) D_X + \Phi(x) D_Y$ of $D_X \in \LND(X)$ and $D_Y \in \LND(Y)$ without requiring both $\Phi(x) \in \Ker D_X$ and $F(y) \in \Ker D_Y$ to hold. However, in contrast to ordinary commuting LND construction, we set additional conditions for the idea to work for fiber products. These conditions are closely tied to the property of morphisms $f$ and $g$ to preserve $\Ga$-orbits.

In the  same section, we establish a relationship between orbits of $\Ga$-generated groups acting on $\Fiber$ and their projections to $X$ and $Y$. Using the Dixmier map, we also give the formula for the kernel of an LND of the form $F(y) D_X + \Phi(x) D_Y$:
\[
\Quot(\Ker D) = \Quot(\Ker D_X) \otimes_{\Quot(\Ker D_Z)} \Quot(\Ker D_Y).
\]
The intersection of such kernels yields the upper bound on $\FML(\Fiber)$.

In the section \ref{sec_fiber_product_affine}, we apply aforementioned results to the case of $Z = \Affine$. There naturally appears the group generated by all $D_X \in \LND(X)$ such that $D_X^2 f(x) = 0$. We name it \textit{the group of the local slice $f$} and denote by $\LS(X, f)$. By a local slice $f$ of $X$ we mean a regular function for which there is $D_X \in \LND(X)$ such that $D_X^2 f(x) = 0$ but $D_X f(x) \neq 0$. Under such definitions, we give the following proposition.

\begin{proposition}
    If $f(x) \in \KK[X]$ is a local slice of $X$, then:
    \[
    \FML(\FiberK) \subseteq \KK(X)^{\LS(X, f)} \otimes_{\KK} \FML(Y).
    \]
    Additionally, if $g(y) \in \KK[Y]$ is a local slice of $Y$ as well, then
    \[
    \FML(\FiberK) \subseteq \FML(X) \otimes_{\KK} \FML(Y).
    \]
\end{proposition}

It implies that if $X$ and $Y$ are generically flexible with local slices $f$ and $g$, then $\FiberK$ is generically flexible. Appearance of $\LS(X, f)$ encourages us to study when $X$ has an open $\LS(X, f)$-orbit, i.e. $\KK(X)^{\LS(X, f)} = \KK$. We show that there is a class of varieties of the form
\[
(\dots((\Affine^{m_1} \times_{\Affine} \Affine^{m_2}) \times_{\Affine} (\Affine^{m_3} \times \dots)) \times_{\Affine} (\dots) \times_{\Affine} \dots )
\]
that has this property.

Using a relationship between $\Ga$-orbits of $\FiberK$ and their projections, we explicitly construct an open subset of flexible points of $\FiberK$. In some cases, the complement to this subset lies entirely in the singular locus. This gives us the flexibility.

\begin{definition}
    Let us define the following subvarieties of $X$
    \[
    \mathcal{D}_f = \VV(D_X f \, | \, D_X \in \LND(X)),
    \]
    \[
    \mathcal{L}_f = \VV(D_X f \, | \, D_X \in \LND(X), \, D_X^2 f = 0, \, D_x f \neq 0).
    \]
    In a similar way, one defines $\mathcal{D}_g$ and $\mathcal{L}_g$ for $Y$.
\end{definition}

\begin{theorem}
    \begin{enumerate}
        \item Let $X$ be $\LS(X, f)$-flexible and $Y$ be flexible. If $\mathcal{L}_f \times_{\Affine} \mathcal{D}_g$ lies in the singular locus of $\FiberK$, then $\FiberK$ is flexible.
        \item Let $X$ and $Y$ be flexible varieties with local slices $f$ and $g$ respectively. If $\mathcal{L}_f \times_{\Affine} \mathcal{L}_g$ lies in the singular locus of $\FiberK$, then $\FiberK$ is flexible.
    \end{enumerate}
\end{theorem}

Firstly, since $\codim (\mathcal{L}_f \times_{\Affine} \mathcal{D}_g) \geq 2$ and $\codim (\mathcal{L}_f \times_{\Affine} \mathcal{L}_g) \geq 2$, in both cases we yield flexibility in codimension one. In other words, such fiber products does not admit a $\SAut$-invariant divisor. Secondly, the specific form of $\mathcal{D}_f$ and $\mathcal{L}_f$ allows us to construct morphisms $f$ and $g$ for any flexible $X$ and $Y$ that guarantee the flexibility of $\FiberK$. Finally, the theorem also gives us an important observation, to prove which, one have to consider the fiber product $(W \times \Affine) \times_{\Affine} Y$.

\begin{corollary}
    If $W \times \Affine$ and $Y$ are flexible, then $W \times Y$ is also flexible. In particular, flexibility of $X \times \Affine$ and $Y \times \Affine$ implies flexibility of $X \times Y \times \Affine$.
\end{corollary}

In the section \ref{sec_suspensions}, we apply our flexibility theorem for $m$-suspensions and trinomial varieties. This gives new flexible and generically flexible examples of $m$-suspensions. For trinomial varieties we yield the same flexible types as in \cite{Flexibility_Trinomials}. 

\section{Preliminaries}\label{sec_preliminaries}

\subsection{Locally nilpotent derivations}\label{ssec_preliminaries_LND}

Throughout this section, we assume that $A$ is a finitely generated, commutative and associative $\KK$-algebra that is an integral domain. Hence $A$ is the algebra $\KKX$ of regular functions of some irreducible affine variety $X$.

\begin{definition}
    A linear map $D: A \rightarrow A$ is called a \emph{derivation} of $A$ if it satisfies the Leibniz rule: $D(a b) = a D b + b D a$.
\end{definition}

\begin{definition}
    A derivation $D$ is called a \emph{locally nilpotent derivation} (LND) if for every $a \in A$ there exists a nonnegative integer $n$ such that $D^n a = 0$.
\end{definition}

The set of all locally nilpotent derivations of $A$ is denoted by $\LND(A)$. Notice that for any algebra $A$ there is always a \textit{trivial} LND that is identically zero: $D \equiv 0$. Henceforth by $D \in \LND(A)$ we always mean a non-trivial LND unless otherwise stated.

As it will be seen later, a non-trivial LND admits the existence of an element called a local slice.

\begin{definition}
    An element $r \in A$ is a \emph{local slice with respect to $D \in \LND(A)$} if $D^2 r = 0$ but $D r \neq 0$. If $r$ is such that $D^2 r = 0$ and $D r = 1$, then it is called a \emph{slice}.
\end{definition}

For a locally nilpotent derivation $D$, there can be multiple local slices. Recall that the \textit{kernel of LND} $D$ is the subalgebra $\Ker D = \{a \, | \, D a = 0\}$ of $A$. It is easy to verify that each pair $r_1, r_2$ of local slices satisfies a linear relation $r_1 D r_2 - r_2 D r_1 = a$ for some $a$ where $D r_1, D r_2, a \in \Ker D$. In contrast, a slice $s$, if it exists, is defined up to addition of an element of the kernel.

We extend the notion of a local slice to the whole algebra $A$.

\begin{definition}
    An element $r \in A$ is a \emph{local slice of $A$} if it is a local slice with respect to some $D \in \LND(A)$. Similarly, the notion of a slice of $A$ is defined.
\end{definition}

Since $A$ is the algebra $\KK[X]$ in the current subsection, we can say that $r$ is a local slice of the variety $X$.

\begin{proposition}\label{principle_1}
    \cite[Principle 1 (a, c, d)]{Freudenburg}. Suppose $D \in \LND(A)$.

    \begin{enumerate}[label=(\alph*)]
        \item $\Ker D$ is factorially closed, i.e. $ab \in \Ker D$ for $a, b \in A$ implies $a, b \in \Ker D$.
        \item If $D \neq 0$, then $D$ admits a local slice $r \in A$.
        \item $\Aut_{\KK}(A)$ acts on $\LND(A)$ by conjugation: $\alpha D \alpha^{-1} \in \LND(A)$ for $\alpha \in \Aut_{\KK}(A)$.
    \end{enumerate}
\end{proposition}

\begin{definition}
    A non-trivial $D \in \LND(A)$ induces the degree function on $A$
    \[
    \deg_D (f) = \min \{n \in \ZZ_{\geq 0} \, | \, D^{n+1} (f) = 0 \}
    \]
    for nonzero $f$. For $f = 0$ we define $\deg_D (0) = - \infty$.
\end{definition}

\begin{definition}
    The \textit{Dixmier map} induced by a local slice $r$ of $D \in \LND(A)$ is a homomorphism $\pi_{D, r} : A \to A_{Dr}$ defined as follows:
    \[
    \pi_{D, r}(f) = \sum_{i \ge 0} \frac{(-1)^i}{i!} D^i(f) \frac{r^i}{(Dr)^i},
    \]
    where $A_{Dr}$ is the localization of $A$ over the set $\{(Dr)^n \, | \, n \in \ZZ_{\geq 0} \}$.
\end{definition}

\begin{proposition}\label{principle_11_Dixmier}
    \cite[Principle 11 (a, d, e)]{Freudenburg}
    Let a non-trivial $D \in \LND(A)$ be given, and set $B = \Ker D$. Choose a local slice $r \in A$ of $D$, and let $\pi_{D, r} : A \to A_{Dr}$ denote the Dixmier map. Then

    \begin{enumerate}[label=(\alph*)]
        \item $\pi_{D, r}(A) \subseteq B_{Dr}$.
        \item $A_{Dr} = B_{Dr}[r]$.
        \item The transcendence degree of $A$ over $B$ is $1$.
    \end{enumerate}
\end{proposition}

Let $\Quot(\Ker D)$ denote the quotient field of $\Ker D$.

\begin{corollary}\label{corollary_quot_kernel_Dixmier}
$\Quot(\Ker D) = \Quot(\pi_{D, r}(A))$.
\end{corollary}

\begin{proof}
    By definition, $\pi_{D, r}(b) = b$ for an element $b$ from $B = \Ker D$. Hence we have the inclusion: $B = \pi_{D, r}(B) \subseteq \pi_{D, r}(A) \subseteq B_{Dr}$. Passing to the quotient fields of algebras, one obtains $\Quot(B) \subseteq \Quot(\pi_{D, r}(A)) \subseteq \Quot(B)$.
\end{proof}

\begin{corollary}\label{Slice_Theorem}
    \cite[Slice Theorem (a, c)]{Freudenburg}
    Assume $D \in \LND(A)$ admits a slice $s$. Then $A = (\Ker D)[s]$ and $\Ker D$ is an affine algebra.
\end{corollary}

Let us elaborate on the Slice Theorem. Under the assumption $A = \KK[X]$, the theorem states that the existence of a slice of $X$ implies the isomorphism $X \cong W \times \Affine$ for some affine variety $W$. Here $W$ can be chosen as $\Spec(\Ker D)$ for any $D \in \LND(X)$ that admits a slice.

\begin{corollary}\label{corollary_kernel_quot_extended}
    Let $\overline{D}$ denote the extension of $D \in \LND(A)$ to a derivation of $\Quot(A)$. Then $\Ker \overline{D} = \Quot(\Ker D)$.
\end{corollary}

Finally, we present conditions under which a linear combination of commuting LNDs is again an LND. The case of two LNDs will be enough for our further purposes. The general case of $n$ commuting LNDs and its proof can be found, for instance, in \cite[Lemma 3.2]{Gaifullin-Dasgupta}. The authors of that paper proposed to name such construction a \emph{$C$-construction}. In this paper, we follow this naming.

\begin{lemma}\label{lemma_c_construction}
Let $D = a D_1 + b D_2$ be a linear combination of $D_1, D_2 \in \LND(A)$ with coefficients $a, b \in A$. Clearly, $D$ is a derivation of $A$. Suppose that $D_1, D_2$ commute and $a \in \Ker \, D_1 \cap \Ker \, D_2$, $b \in \Ker D_2$. Then $D \in \LND(A)$.
\end{lemma}

\begin{proof}
We assume that $a, b \neq 0$ since otherwise the local nilpotence of $D$ follows immediately. The derivation $a D_1$ is locally nilpotent and satisfies $[a D_1, D_2] = 0$. Hence, without loss of generality, we can also assume that $a = 1$ and $D = D_1 + b D_2$ for a nonzero $b \in \Ker D_2$.

Let $k$ be a degree $\deg_{D_1} b$, which is a nonnegative integer. Upon expanding $(D_1 + b D_2)^n$, it is easy to verify that up to a constant every summand is of the form
\[
b^{r_0} (D_1 b)^{r_1} \dots (D_1^k b)^{r_k} D_1^i D_2^j, \;\;\;\; i, j, r_0, \dots, r_k \in \ZZ_{\geq 0}.
\]
The exponents for each summand satisfy two conditions. The first one says that $b$ appears the same number of times as $D_2$. The second one says that the total number of occurrences of $D_1$ and $D_2$ must be $n$.
\[
\sum_{l = 0}^k r_l = j, \;\;\;\; i + j + \sum_{l = 0}^k l r_l = n.
\]
This yields the inequality $n \leq i + (k + 1)j$, from which we derive
\[
\frac{n}{k + 1} \leq i + j.
\]

Now, chose an arbitrary $c \in A$ and then a nonnegative integer $m$ for which $D_1^m c = D_2^m c = 0$. Such $m$ exists due to the local nilpotence of $D_1$ and $D_2$. Setting $n = 2m(k + 1)$, we obtain $2m \leq i + j$, and either $i$ or $j$ is greater than or equal to $m$. Consequently, $D_1^i D_2^j \, c = 0$, and every summand of $(D_1 + b D_2)^n$ vanishes.
\end{proof}

\subsection{Algebraically generated subgroups and flexibility}\label{ssec_preliminaries_flexibility}

For $D \in \LND(A)$ and $t \in \KK$, there is an automorphism $\exp(t D)$ of $A$ defined by the series
\[
\exp(t D)(a) = \sum_{i \geq 0} \frac{t^i}{i!} D^i a.
\]
Since $D$ is locally nilpotent, the sum is finite, so $\exp(t D)$ is well defined. The map $t \rightarrow \exp(t \delta)$ defines a homomorphism $\Ga \rightarrow \Aut(A)$. Its image
\[
\{\exp(t D) \mid t \in \KK\}
\]
is called a \textit{$\Ga$-subgroup of $\Aut(A)$}. It is often denoted by $H_D$, but we will mainly use the notation $\exp(\KK D)$ instead. It is well known that every homomorphism $\Ga \rightarrow \Aut(A)$ arises as such exponential map. Moreover, there is a \textit{one-to-one correspondence} between $\Ga$-subgroups of $\Aut(A)$ and locally nilpotent derivations of $A$. Each $D \in \LND(A)$ defines a vector field on the variety $X = \Spec(A)$. At every point $x \in X$, this vector field, which is also denoted by $D$, determines the tangent vector to the orbit $e^{\KK D} \ldotp x$ of the corresponding $\Ga$-subgroup.

From now, we follow the paper \cite{Arzhantsev-flexible} as we define notions of $\Ga$-generated subgroups and flexibility.

A subgroup $H$ of the automorphism group $\Aut(X)$ is called \textit{algebraic} if it admits the structure of an algebraic group such that the natural map $H \times X \rightarrow X$ is a morphism of algebraic varieties. For example, $\Ga$-subgroups of $\Aut(X)$ are algebraic ones.

\begin{definition}
    A subgroup $G$ of $\Aut(X)$ is called \textit{algebraically generated} if it is generated as an abstract group by a family $\mathcal{G}$ of connected algebraic subgroups of $\Aut(X)$. In particular case, when the family consists only of $\Ga$-subgroups, $G$ will be called \textit{$\Ga$-generated}.
\end{definition}

Let $G$ be a $\Ga$-generated subgroup. The vector fields in $\LND(X)$ generating $\Ga$-subgroups of $G$ form a subset $\LND(G) \subseteq \LND(X)$. This subset is closed under replicas $\delta \mapsto f \delta$ for $f \in \Ker \, \delta$ and under conjugation $\delta \mapsto g \delta g^{-1}$ for $g \in G$. Consider a subset $\mathcal{N} \subseteq \LND(G)$ such that the corresponding family of $\Ga$-subgroups generates $G$. The set $\mathcal{N}$ is called a \emph{generating set} of $G$, and we write $G = \langle \mathcal{N} \rangle$.

\begin{definition}
    We call the subgroup of $\Aut(X)$ that is algebraically generated by all $\Ga$-subgroups the \emph{special automorphism group of $X$} and denote by $\SAut(X)$.
\end{definition}

Therefore, if $G$ is $\Ga$-generated, then it is a subgroup of $\SAut(X)$.

\begin{proposition}
    \cite[Proposition 1.3]{Arzhantsev-flexible}
    If the subgroup $G \subseteq \Aut(X)$ is algebraically generated, then for every point $x \in X$ the orbit $G \ldotp x$ is locally closed.
\end{proposition}

\begin{proposition}\label{proposition_orbit_alg_generated_group}
    \cite[Proposition 1.5]{Arzhantsev-flexible}
    There are (not necessarily distinct) subgroups $H_1, \dots, H_s \in \mathcal{G}$ such that
    \[
    G \ldotp x = (H_1 \cdot H_2 \cdot \dots \cdot H_s) \ldotp x \;\; \forall x \in X.
    \]
\end{proposition}

Fix an arbitrary point $x \in X$ and choose a sequence of subgroups $H_1, \dots, H_s \in \mathcal{G}$ as in proposition \ref{proposition_orbit_alg_generated_group}. Since a connected algebraic group is irreducible, the image under morphism
\[
\mu: H_1 \times H_2 \times \dots \times H_s \rightarrow X
\]
defined by the map $(h_1, h_2, \dots, h_s) \mapsto (h_1 \cdot h_2 \cdot \dots \cdot h_s) \ldotp x$ must be irreducible as well. It coincides with the orbit $G \ldotp x$, so \textit{$G \ldotp x$ is irreducible for every $x \in X$}. Note that the closure $\overline{G \ldotp x}$ is irreducible as well.

\begin{proposition}
    \cite[Proposition 1.8]{Arzhantsev-flexible}
    Assume that the generating family $\mathcal{G}$ of connected algebraic subgroups is closed under conjugation in $G$, i.e. $g H g^{-1} \in \mathcal{G}$ for all $g \in G$ and $H \in \mathcal{G}$. Then there is a sequence $H = (H_1, \dots, H_s)$ in $\mathcal{G}$ such that for all $x \in X$ the tangent space $T_x (G \ldotp x)$ of the orbit $G \ldotp x$ is spanned by the tangent spaces
    \[
    T_x (H_1 \ldotp x), \dots, T_x (H_s \ldotp x).
    \]
\end{proposition}

There is no guarantee that $T_x (G \ldotp x)$ is spanned by $T_x (H_1 \ldotp x), \dots, T_x (H_s \ldotp x)$ if the family $\mathcal{G}$ is not closed under conjugation (see example in \cite[Remark 1.9]{Arzhantsev-flexible}).

\begin{definition}
    Let $G$ be an algebraically generated subgroup of $\Aut(X)$ and $\mathcal{G}$ be its generating family closed under conjugation in $G$. A point $x \in X_{\reg}$ is \textit{$G$-flexible} if the tangent space $T_x X$ at $x$ is spanned by the subspaces $T_x (H \ldotp x)$ of all $H \in \mathcal{G}$.
\end{definition}

In case of a $\Ga$-generated subgroup $G$ subspaces $T_x (H \ldotp x)$ are just tangent vectors to the orbits of $H \in \mathcal{G}$. The correspondence between $\Ga$-subgroups and LNDs tells us that these tangent vectors are, in fact, vector fields $D \in \LND(G)$. So $G$-flexibility means that $T_x X$ is spanned by vector fields $D \in \LND(G)$ at $x$.

\begin{corollary}
    \cite[Corollary 1.11]{Arzhantsev-flexible}

    \begin{enumerate}[label=(\alph*)]
        \item A point $x \in X_{\reg}$ is $G$-flexible if and only if the orbit $G \ldotp x$ is open in $X$.
        \item An open $G$-orbit (if it exists) is unique and consists of all $G$-flexible points in $X_{\reg}$.
    \end{enumerate}
\end{corollary}

\begin{definition}
    $X$ is \textit{generically $G$-flexible} if $G$ acts on $X$ with an open orbit.

    $X$ is \textit{$G$-flexible} if each regular point is $G$-flexible. Equivalently, $X$ is \textit{$G$-flexible} if $G$ acts on $X_{\reg}$ transitively.
\end{definition}

In particular, if a point $x \in X_{\reg}$ is $\SAut(X)$-flexible then it is called \textit{flexible}. There is a simple observation that $G$-flexibility with respect to some $\Ga$-generated subgroup $G$ implies ordinary flexibility.

\subsection{Makar--Limanov invariant}\label{ssec_preliminaries_ML}

\begin{definition}
The \textit{Makar-Limanov invariant} of $X$ is the intersection of kernels of all LNDs of $X$
\[
\ML(X) = \bigcap_{D \in \LND(X)} \Ker D.
\]
\end{definition}

It is known that $\ML(X)$ is a finitely generated subalgebra of $\KKX$. The kernel $\Ker D$ of $D \in \LND(X)$ coincides with the set of regular invariants $\KKX^{H_D}$ with respect to the natural action of the group $H_D = \exp(\KK D)$ on $\KKX$. Hence $\ML(X)$ is the algebra $\KKX^{\SAut(X)}$ of regular $\SAut(X)$-invariants.

\begin{definition}
The \textit{field Makar-Limanov invariant} of $X$ is defined as the intersection of kernels
\[
\FML(X) = \bigcap_{D \in \LND(X)} \Ker \overline{D},
\]
where $\overline{D}$ is the extension of $D \in \LND(X)$ to the field of rational functions $\FKX = \Quot(\KKX)$.
\end{definition}

By corollary \ref{corollary_kernel_quot_extended}
\[
\FML(X) = \bigcap_{D \in \LND(X)} \Quot(\Ker D),
\]
which is the subfield of $\FKX$. It can be proved in a similar to $\ML(X)$ way that $\FML(X)$ is the subfield of $\FKX$ of rational $\SAut(X)$-invariants: $\FML(X) = \FKX^{\SAut(X)}$. The same reasoning for an arbitrary $\Ga$-generated $G$ gives the following.

\begin{proposition}
    For a $\Ga$-generated subgroup $G = \langle \mathcal{N} \rangle$ its sets of regular and rational $G$-invariants are
    \[
    \KK[X]^G = \bigcap_{D \in \mathcal{N}} \Ker D, \;\;\;\; \KK(X)^G = \bigcap_{D \in \mathcal{N}} \Quot(\Ker D).
    \]
\end{proposition}

It easily follows from the notion of the generating set $\mathcal{N} \subseteq \LND(G)$, so the proof is omitted.

The following proposition translates the property of generic $G$-flexibility to the language of rational $G$-invariants.

\begin{proposition}
    \cite[Corollary 1.14]{Arzhantsev-flexible}
    Let $G$ be an algebraically generated group acting on $X$. Then $G$ has an open orbit in $X$ if and only if $\FKX^G = \KK$.
\end{proposition}

Its particular case is especially important.

\begin{proposition}
    \cite[Proposition 5.1]{Arzhantsev-flexible}
    An irreducible affine variety $X$ possesses a flexible point if and only if the group $\SAut(X)$ acts on $X$ with an open orbit, if and only if the field Makar-Limanov invariant $\FML(X)$ is trivial. In the latter case $X$ is unirational.
\end{proposition}

Lastly, there is a property that is opposite to generic flexibility. An affine variety $X$ is \textit{rigid} if $\ML(X) = \KKX$ or, equivalently, if $X$ does not admit non-trivial $\Ga$-actions.

\section{Fiber product}\label{sec_fiber_product}

\begin{definition}
    Let $f: X \rightarrow Z$ and $g: Y \rightarrow Z$ be morphisms of affine varieties $X, Y$ and $Z$. There exists an affine variety $\Fiber$ that makes the diagram
    \[
    \begin{tikzcd}[sep=large]
    \Fiber \arrow{r}{\pi_X} \arrow{d}{\pi_Y} & X \arrow{d}{f} \\
    Y \arrow{r}{g} & Z
    \end{tikzcd}
    \]
    commutative and which has a universal property. Such variety is called \emph{the fiber product} of $X$ and $Y$ over $Z$. Here $\pi_X$ and $\pi_Y$ denote projection morphisms of $\Fiber$ to $X$ and $Y$ respectively.
\end{definition}

If $Z$ is a point, then the fiber product is simply a Cartesian product of $X$ and $Y$. Hence we always assume that $Z$ is not zero-dimensional. We also denote morphism $X \times_Z Y \rightarrow Z$ by $(f, g)$, which equals $f \circ \pi_X = \pi_Y \circ g$.

Consider $Z$ being embedded in an affine space $\Affine^m$ with coordinates $z_1, \dots, z_m$ and denote coordinate functions of morphisms $f: X \rightarrow Z$ and $g: Y \rightarrow Z$ as $f = (f_1, \dots, f_m)$ and $g = (g_1, \dots, g_m)$. Under such notation, $\Fiber$ is defined by the following system of polynomial equations
\[
\VV(g(y) - f(x)) = \VV(g_i(y) - f_i(x) \mid i = 1, \dots, m) \subseteq X \times Y.
\]
The algebra of regular functions of $\Fiber$ is the tensor product $\KK[X] \otimes_{\KK[Z]} \KK[Y]$.

For convenience, \textit{we may assume that $f$ and $g$ are dominant}. Indeed, first replace $Z$ by the closure of the common image: $\widehat{Z} = \overline{f(X)} \cap \overline{g(Y)}$. Then replace varieties by the respective preimages: $X$ by $\widehat{X} = f^{-1}(\widehat{Z})$ and $Y$ by $\widehat{Y} = g^{-1}(\widehat{Z})$. The new fiber product $\widehat{X} \times_{\widehat{Z}} \widehat{Y}$ coincides with the old one $\Fiber$ and is defined via the restrictions of morphisms $f |_{\widehat{X}}$ and $g |_{\widehat{Y}}$. These restrictions are dominant.

The dominance of morphisms allows us to compute the dimension of the fiber product
\[
\dim (\Fiber) = \dim X + \dim Y - \dim Z.
\]
Let us check that. The dimension of a generic fiber $\pi_Y^{-1}(y)$ is $\dim (\Fiber) - \dim Y$. Since $g$ is dominant, there is a general $y \in Y$ that is mapped to a general $z \in Z$. Hence the generic fiber $\pi_Y^{-1}(y) = f^{-1}(z) \times \{y\}$ for $z = g(y)$ has $f^{-1}(z)$ generic, of dimension $\dim X - \dim Z$. Combining two formulas yields the claim.

Note that $\Fiber$ can fail to be irreducible even when both $X$ and $Y$ are irreducible. This is the case, for example, for the fiber product $\VV(y^2 - x^2)$ of $X = \Affine$ and $Y = \Affine$ with morphisms $f(x) = x^2$ and $g(y) = y^2$. This forces us \textit{to assume that $\Fiber$ is irreducible} to derive the formula for $\FML(\Fiber)$ and to study flexibility. For the subsections \ref{ssec_fiber_product_lnd_extension}, \ref{ssec_fiber_product_orbit_morphisms} and \ref{ssec_fiber_product_Ga_orbits}, however, we do not require this.

Finally, we would like to point out that if $f: X \rightarrow Z$ is flat and has irreducible generic fibers then $\Fiber$ is irreducible. Indeed, then the projection $\pi_Y$ is flat as a base change of $f$ and has irreducible generic fibers which are isomorphic to generic fibers of $f$. It is known that this implies irreducibility of $\Fiber$.

\subsection{Extension of locally nilpotent derivations}\label{ssec_fiber_product_lnd_extension}

Given $D_X \in \LND(X)$ and $D_Y \in \LND(Y)$, we can naturally extend them to $X \times Y$ by letting $D_X y = 0$ and $D_Y x = 0$. Denoting extensions by the same letters, we see that $D_X$ and $D_Y$ commute on $\KK[X \times Y]$. This enables us to apply \textit{$C$-construction} (see lemma \ref{lemma_c_construction}) to obtain $D \in \LND(X \times Y)$ of the form $D = F(y) D_X + \Phi(x) D_Y$. To descend $D$ to the fiber product $\Fiber$ we must provide the equality $D f(x) = D g(y)$, i.e.
\[
F(y) D_X f(x) = \Phi(x) D_Y g(y).
\]
Note that under this one expression is meant the system $F(y) D_X f_i(x) = \Phi(x) D_Y g_i(y)$ for $i = 1, \dots, m$. If $D_X f(x) = 0$, we can simply set $D = D_X$ and satisfy the system apriori. The same holds for $D_Y g(y) = 0$ and $D = D_Y$. In the following lemma we assume the general case and propose conditions for $D$ to descend to $\Fiber$.

\begin{lemma}\label{lemma_c_construction_fiber_product}
    Let $D_X$ and $D_Y$ be locally nilpotent derivations on $X$ and $Y$ respectively such that $D_X f(x) \neq 0$ and $D_Y g(y) \neq 0$. Consider a derivation $D = F(y) D_X + \Phi(x) D_Y$ of $\Fiber$, for which either $\Phi(x) \in \Ker D_X$ or $F(y) \in \Ker D_Y$ holds. Assume there exists $D_Z \in \LND(Z)$ such that
    \[
    D_X f(x) = \Phi(x) f^{*}(D_Z z),
    \]
    \[
    D_Y g(y) = F(y) g^{*}(D_Z z).
    \]
    Then $D$ is locally nilpotent on $\Fiber$.
\end{lemma}

\begin{proof}
    Without loss of generality, let $\Phi(x) \in \Ker D_X$ and $F(y)$ be arbitrary. Since $\Phi(x) \in \Ker D_X \cap \Ker D_Y$ and $F(y) \in \Ker D_X$, local nilpotence of $D$ on $X \times Y$ follows from the lemma \ref{lemma_c_construction}. The straightforward verification of $D f(x) = D g(y)$ gives us
    \[
    \Phi(x) F(y) f^{*}(D_Z z) = \Phi(x) F(y) g^{*}(D_Z z),
    \]
    which is true considering the relation $f(x) = g(y)$ in the algebra $\KK[\Fiber]$. Hence $D$ descends to a locally nilpotent derivation on $\Fiber$.
\end{proof}

\begin{definition}
    Let $D_X \in \LND(X)$. If $D_X f(x) \neq 0$ and there exists $D_Y \in \LND(Y)$ such that all conditions of lemma \ref{lemma_c_construction_fiber_product} holds, then $D = F(y) D_X + \Phi(x) D_Y$ is called \textit{an extension of $D_X$ along $D_Z$} or simply \textit{an extended LND}. If $D_X f(x) = 0$, then $D = D_X$ is an extended LND along any $D_Z$. All extended LNDs generate the group of \textit{extended special automorphisms} that we denote as $\SAut(\Fiber)_{ext}$.
\end{definition}

\begin{remark}
    Let us notice that under conditions of lemma \ref{lemma_c_construction_fiber_product} $D_X$ is a so-called quasi-extension of $D_Z$ for a subalgebra $\KK[Z] \hookrightarrow \KK[X]$; see \cite[Section 2.6]{Freudenburg}. In the same way, $D_Y$ is a quasi-extension of $D_Z$.
\end{remark}

As in the following corollary, we will often consider that $\Phi(x) \in \Ker D_X$ and $F(y) \in \KK[Y]$.

\begin{corollary}\label{corollary_c_construction_polynomial}
    Under conditions of lemma \ref{lemma_c_construction_fiber_product}, assuming for concreteness that $\Phi(x) \in \Ker D_X$, for any $L(z) \in \KK[Z]$ and positive integer $N$ we have
    \[
    D_X^N L(f(x)) = \Phi^N(x) f^{*}(D_Z^N L(z)),
    \]
    \[
    D_Y L(g(y)) = F(y) g^{*}(D_Z L(z)).
    \]
    In particular, we yield $\deg_{D_Z} L(z) = \deg_{D_X} L(f(x))$.
\end{corollary}

\begin{proof}
    Since $f$ is dominant, there is an injection $\KK[Z] \hookrightarrow \KK[X]$. By taking the localization $\KK[X]_{\Phi}$, we see that $\KK[Z]$ is a subalgebra of $\KK[X]_{\Phi}$. An LND $\hat{D}_X = \frac{1}{\Phi(x)} D_X$ of the localization $\KK[X]_{\Phi}$ coincides with $D_Z$ on the subalgebra $\KK[Z]$:
    \[
    \hat{D}_X f(x) = f^{*}(D_Z z).
    \]
    This implies $\hat{D}_X^n L(f(x)) = f^{*}(D_Z^n L(z))$, and hence the first formula of the corollary is proved. The second one is obtained by a straightforward calculation. The equality of degrees $\deg_{D_Z} L(z) = \deg_{D_X} L(f(x))$ follows from the corresponding equality for $\hat{D}_X$ and $D_Z$.
\end{proof}

\begin{corollary}\label{corollary_c_construction_kernel}
    Under conditions of lemma \ref{lemma_c_construction_fiber_product},
    \[
    (f^{*})^{-1}(\Ker D_X) = \Ker D_Z, \;\;\;\; (g^{*})^{-1}(\Ker D_Y) = \Ker D_Z.
    \]
    The same relation is true for quotients of kernels.
\end{corollary}

\begin{proof}
    Immediate, follows from corollary \ref{corollary_c_construction_polynomial} and injectivity of $f^{*}$ and $g^{*}$.
\end{proof}

There is no guarantee that $D_X \in \LND(x)$ and $D_Z \in \LND(Z)$ exist such that $D_X f(x) = \Phi(x) f^{*}(D_Z z)$ holds for some nonzero $\Phi(x) \in \KK[X]$. That is the case with the embedding $f: \Affine \setminus \{0\} \hookrightarrow \Affine$, where $\Affine \setminus \{0\}$ is rigid, i.e. does not admit a nonzero LND.

There is another example illustrating that we may not find proper $D_Z$ for a given $D_X$. It is related to the Generalized Zariski Cancellation problem that asks whether from $X \times \Affine \cong Y \times \Affine$ it follows that $X \cong Y$? The first counterexample was obtained by Danielewski in \cite{Danielewski}. He proved that the cylinders over non-isomorphic varieties of the form $\{x^ny = f(z)\}$ for $n = 1$ and $n = 2$ are isomorphic:
\[
\{x^2y = f(z)\} \times \Affine \cong \{xy = f(z)\} \times \Affine.
\]
However, the \textit{explicit} isomorphism was constructed later. It can be found, for instance, in the paper \cite{Danielewski_Cylinders}, where authors studied methods of obtaining explicit isomophisms between cylinders over Danielewski surfaces. In the following example we use the isomorphism from this paper.

\begin{example}
    Consider $X = \{xy = z^2 - 1\} \times \Affine$ and $Z = \{u^2 v = t^2 - 1\}$. A morphism $f: X \rightarrow Z$ may be obtained as the composition of an isomorphism between cylinders over Danielewski varieties and of a projection:
    \[
    \{xy = z^2 - 1\} \times \Affine \rightarrow \{u^2 v = t^2 - 1\} \times \Affine \rightarrow \{u^2 v = t^2 - 1\}.
    \]
    Let $w$ denote the coordinate on $\Affine$, then according to the paper \cite{Danielewski_Cylinders} $f$ is defined by
    \[
    f(x, y, z, w) = (x, x^2w^2 + w (3z - z^3) + y^2\left(\frac{1}{4}z^2 - 1\right), x^2w + \frac{1}{2} (3z - z^3)).
    \]

    Variety $Z$ is known to have the Makar-Limanov invariant equal $\KK[u]$. Hence any LND $D_Z$ of this variety contains $u$ in its kernel. By the corollary \ref{corollary_c_construction_kernel}, all LNDs $D_X$ of $X$, for which $D_X f(x) = \Phi(x) f^{*}(D_Z z)$ is true, must have $f^{*}(u) = x$ in their kernel. Since $X$ is flexible, its Makar-Limanov invariant is trivial. Therefore, there is $D_X$ which kernel does not contain $x$. For instance, as such $D_X$ we can take    
    \[
    D_X = 2z \frac{\partial}{\partial x} + y \frac{\partial}{\partial z}.
    \]
\end{example}

Among all fiber products there is one type with a special interest to us. For a fiber product over $\FiberK$ and the LND $D_Z = \frac{d}{dz}$ of $Z = \Affine$ conditions of the lemma \ref{lemma_c_construction_fiber_product} become as simple as they can be
\[
D_X^2 f(x) = 0, \, D_X f(x) \neq 0
\]
with no restrictions on $D_Y$. So when $X$ and $Y$ are non-rigid and $f$ is a local slice, then $\FiberK$ is also non-rigid.

We will thoroughly study a fiber product over the affine line later. For now, we end this subsection with a remark.

\begin{remark}
    Consider a fiber product $\FiberK$ defined by morphisms $f: X \rightarrow \Affine$ and $g: Y \rightarrow \Affine$. We present an LND extension technique for $\FiberK$ that is more general than what we mentioned earlier.
    
    Fix $D_Y \in \LND(Y)$ that admit $g$ as its local slice and denote $h = D_Y g$. We have
    \[
    \KKX \otimes_{\KK} (\Ker D_Y)_h \cong (\KKX \otimes_{\KK} (\Ker D_Y)_h[t]) / (f - ht),
    \]
    since $\frac{f}{h}$ lies in the left algebra. Note that we do not require $\Ker D_Y$ to be finitely generated. Using a Slice Theorem one can arrange the isomorphism
    \[
    (\Ker D_Y)_h[t] \cong \KK[Y]_h
    \]
    by sending $t$ to $\frac{g}{h}$. This yields the isomophism of localizations
    \[
    \KKX \otimes_{\KK} (\Ker D_Y)_h \cong \KK[\FiberK]_h,
    \]
    under which $\frac{\partial}{\partial t}$ maps to $D_Y$.

    Given an LND $D$ on algebra $\KKX \otimes_{\KK} \Ker D_Y$ with $Dh = 0$, we restrict it to the localization and then extend to LND $D^{'}$ on $\KK[\FiberK]_h$ by letting $D^{'} t = \frac{D f}{h}$, i.e. $D^{'}g = Df$. All that is left to do is to multiply $D^{'}$ by $h$ to get an LND on $\KK[\FiberK]$.
    \[
    \widehat{D} = h D^{'} = h \left(D + \frac{D f}{h} \frac{\partial}{\partial t}\right) = (D_Y g) D + (D f) D_Y.
    \]
    If $Df = 0$, then we simply take $\widehat{D} = D$. It is easy to prove $\Ker \widehat{D} = \Ker D$ in a similar to lemma \ref{lemma_extended_LND_kernel} way.

    This extension method combines both lemma \ref{lemma_c_construction_fiber_product} (take $D = D_X$) and Bhatwadekar's technique (take $D = E$, an LND on $\Ker D_Y$ with $Eh = 0$). The latter can be found in \cite{Non-cancellative}.
\end{remark}

\subsection{Orbit-preserving and orbit-equivariant morphisms}\label{ssec_fiber_product_orbit_morphisms}

In this subsection we do not require $f: X \rightarrow Z$ and $g: Y \rightarrow Z$ to be dominant. Let us investigate what is actually meant by conditions of lemma \ref{lemma_c_construction_fiber_product} in terms of $\Ga$-orbits. We begin with a lemma that will be used not only here but in the future as well.

\begin{lemma}\label{lemma_orbit_preserving_morphism}
    Let $g: Y \rightarrow Z$ be a morphism and $D_Y \in \LND(Y)$, $D_Z \in \LND(Z)$. Assume that $D_Y g(y) = F(y) g^{*}(D_Z z)$ holds for some $F(y) \in \KK[Y]$.
    
    \begin{enumerate}
        \item For any $y \in Y$ morphism $g$ restricts to a morphism of orbits $g: e^{\KK D_Y} \ldotp y \rightarrow e^{\KK D_Z} \ldotp z$, where $z = g(y)$.
        \item Denote by $U_Y$ the open set of $Y$ that consists of all points $y$ such that $\exists N : D_Y^N F(y) \neq 0$. Then $g: e^{\KK D_Y} \ldotp y \rightarrow e^{\KK D_Z} \ldotp z$ is surjective on $U_Y$ and has the image $g(e^{\KK D_Y} \ldotp y) = z$ outside of $U_Y$.
    \end{enumerate}
\end{lemma}

\begin{proof}
    Fix $y_0 \in Y$ and denote $z_0 = g(y_0)$. Let $\mathcal{O}_{y_0}$ and $\mathcal{O}_{z_0}$ be $\Ga$-orbits $e^{\KK D_Y} \ldotp y_0$ and $e^{\KK D_Z} \ldotp z_0$ respectively. Recall that orbits of a unipotent group are always closed.

    Assume the ideal of $\mathcal{O}_{z_0}$ is $(h_1(z), \dots, h_k(z))$. For functions $h_1(z), \dots, h_k(z)$ and a nonnegative integer $N$ all expressions $(D_Z^N h_i) (z_0) = 0$ since $(e^{t D_Z} h_i)(z_0) = 0$ for any $t \in \KK$. Computation of $D_Y^M h_i(g(y))$ at $y_0$ for a nonnegative $M$ yields a linear combination of expressions of the form $(D_Z^N h_i) (z_0)$. Hence all expressions $(D_Y^M g^{*}(h_i)) (y_0)$ vanish and the orbit $\mathcal{O}_{y_0}$ lies in $\VV(h_1(g(y)), \dots, h_k(g(y)))$. This leads to $g(\mathcal{O}_{y_0}) \subseteq \mathcal{O}_{z_0}$.

    In conclusion, $g$ restricts to a morphism of $\Ga$-orbits $g: \mathcal{O}_{y_0} \rightarrow \mathcal{O}_{z_0}$. There is a map of corresponding tangent spaces $d_y g: T_y \mathcal{O}_{y_0} \rightarrow T_{g(y)} \mathcal{O}_{z_0}$, where $T_y \mathcal{O}_{y_0}$ is spanned by the tangent vector $D_Y$ and $T_{g(y)} \mathcal{O}_{z_0}$ --- by $D_Z$. If there exists a point $y$ of $\mathcal{O}_{y_0}$ that makes $d_y g$ surjective, then $g: \mathcal{O}_{y_0} \rightarrow \mathcal{O}_{z_0}$ is dominant. But whether $\mathcal{O}_{z_0}$ is a single point or $\Affine$, dominance in this case always implies surjectivity.

    If $y_0 \in U_Y$, i.e. for some $N$ there is $D_Y^N F(y_0) \neq 0$, then we can find a point $y$ of $\mathcal{O}_{y_0}$ that has nonzero $F(y)$. It follows from $e^{t D_Y} F(y_0)$ being a non-constant regular function of $t$. Such $y$ makes $d_y g$ surjective since $d_y g$ maps $D_Y$ to $D_Y g^{*} = F(y) D_Z$. Thus, $g: \mathcal{O}_{y_0} \rightarrow \mathcal{O}_{z_0}$ is surjective. For $y_0$ outside of $U_Y$, the differential $d_y g$ sends $T_y \mathcal{O}_{y_0}$ to zero for any $y \in \mathcal{O}_{y_0}$. Hence the image $g(\mathcal{O}_{y_0})$ cannot be anything but a single point $z_0$.
\end{proof}

Due to this lemma, there is a need for defining two types of morphisms that preserve orbits.

\begin{definition}
    For $\Ga$-actions on $Y$ and $Z$, we call morphism $g: Y \rightarrow Z$ an \textit{orbit-preserving} if it maps $\Ga$-orbits to $\Ga$-orbits
    \[
    g: e^{\KK D_Y} y \rightarrow e^{\KK D_Z} g(y), \;\; \forall y \in Y.
    \]
    $g$ is \textit{degenerate} when an image of each $\Ga$-orbit is a single point and \textit{non-degenerate} otherwise.
\end{definition}

Degenerate $g$ corresponds to the case when all $\Ga$-orbits are located inside fibers $g^{-1}(z)$ or, equivalently, when $D_Y g(y) = 0$.

\begin{definition}
    For $\Ga$-actions on $X$ and $Z$, we call morphism $f: X \rightarrow Z$ an \textit{orbit-equivariant} if
    \[
    f(t \circ x) = c(x) t \circ f(x), \;\; \forall x \in X, \, \forall t \in \KK
    \]
    for some $c(x) \in \KK[X]$ that is constant along $\Ga$-orbits.
\end{definition}

Note, that if $f$ is orbit-equivariant, then it is orbit-preserving.

\begin{proposition}\label{proposition_orbit_preserving_criteria}
    Conditions of lemma \ref{lemma_c_construction_fiber_product} and two types of morphisms are related in the following way.

    \begin{enumerate}
        \item If $D_Y g(y) = F(y) g^{*}(D_Z z)$ holds, then $g$ is orbit-preserving relative to $D_Y$ and $D_Z$. Conversely, if $g$ is orbit-preserving relative to $D_Y$ and $D_Z$, then $F_1(y) D_Y g(y) = F_2(y) g^{*}(D_Z z)$ is true for some $F_1(y) \in \Ker D_Y$.
        \item $D_X f(x) = \Phi(x) f^{*}(D_Z z)$ holds for some $\Phi(x) \in \Ker D_X$ if and only if morphism $f$ is orbit-equivariant relative to $D_X$ and $D_Z$.
    \end{enumerate}
\end{proposition}

\begin{proof}
    1. If the condition holds, then $g$ is orbit-preserving by lemma \ref{lemma_orbit_preserving_morphism}. Conversely, assume that $g$ is orbit-preserving. Let us prove that $F_1(y) D_Y g(y) = F_2(y) g^{*}(D_Z z)$ holds for some $F_1(y) \in \Ker D_Y$ and $F_2(y) \in \KK[Y]$.

    As in the proof of the lemma \ref{lemma_orbit_preserving_morphism}, we denote by $\mathcal{O}_y$ and $\mathcal{O}_{g(y)}$ $\Ga$-orbits $e^{\KK D_Y} y$ and $e^{\KK D_Z} g(y)$ respectively. By definition of an orbit-preserving morphism, we have $g: \mathcal{O}_y \rightarrow \mathcal{O}_{g(y)}$ for any $y \in Y$. Its differential $d_y g: T_y \mathcal{O}_y \rightarrow T_{g(y)} \mathcal{O}_{g(y)}$ sends $D_Y$ to $D_Y g^{*}$. Since $T_{g(y)} \mathcal{O}_{g(y)}$ is spanned by the vector $D_Z$ at $z = g(y)$, there exists a rational function $F(y) \in \KK(Y)$ such that
    \[
    D_Y g(y) = F(y) g^{*}(D_Z z).
    \]
    In particular, from this equality we easily calculate that for any $L(z) \in \KK[Z]$
    \[
    D_Y g^{*}(L(z)) = F(y) g^{*}(D_Z L(z)).
    \]

    Denote the image of the algebra $\KK[Z]$ under LND $D_Z$ by $D_Z \, \KK[Z]$. Assume the intersection $g^{*}(D_Z \, \KK[Z]) \cap \Ker D_Y$ has a nonzero element $g^{*}(D_Z L(z))$. Formula above gives us $F_1(y) = F(y) F_2(y)$, where $F_1(y) = g^{*}(D_Z L(z)) \in \Ker D_Y$ and $F_2(y) = D_Y g^{*}(L(z)) \in \KK[Y]$. Multiplying both sides of $D_Y g(y) = F(y) g^{*}(D_Z z)$ by $F_1(y)$, we yield the desired equality $F_1(y) D_Y g(y) = F_2(y) g^{*}(D_Z z)$.

    Assume the opposite $g^{*}(D_Z \KK[Z]) \cap \Ker D_Y = 0$, and denote by $\KK[Z]_i$ the set of all elements that has degree $\deg_{D_Z} = i$. Let us prove by induction that $g^{*}(D_Z \, \KK[Z]_i) = 0$ for all nonnegative integer $i$. 

    In the base case of $\KK[Z]_0 = \Ker D_Z$ we have an obvious equality $g^{*}(D_Z \, \KK[Z]_0) = 0$. Now, assume that $g^{*}(D_Z \, \KK[Z]_i) = 0$ holds for some $i > 0$. We begin with an observation that by the formula $D_Y g^{*}(L(z)) = F(y) g^{*}(D_Z L(z))$ if $g^{*}(D_Z L(z)) = 0$, then $g^{*}(L(z)) \in \Ker D_Y$. Therefore, $g^{*}(D_Z \, \KK[Z]_i) = 0$ immediately implies $g^{*}(\KK[Z]_i) \subseteq \Ker D_Y$. But $D_Z \, \KK[Z]_{i+1} \subseteq \KK[Z]_i$ and $g^{*}(D_Z \, \KK[Z]) \cap \Ker D_Y = 0$. Then
    \[
    g^{*}(D_Z \, \KK[Z]_{i+1}) \cap \Ker D_Y = g^{*}(D_Z \, \KK[Z]_{i + 1}) = 0.
    \]

    In such way we obtained $g^{*}(D_Z \, \KK[Z]) = 0$ thus proving $D_Y g(y) = 0$. This corresponds to $g$ being a degenerate orbit-preserving morphism.

    2. From $D_X f(x) = \Phi(x) f^{*}(D_Z z)$, $\Phi(x) \in \Ker D_X$ it follows that
    \[
    f(e^{t D_X} x) = e^{t \Phi(x) D_Z} f(x), \;\; \forall x \in X, \, \forall t \in \KK,
    \]
    where $\Phi(x)$ is constant along $\Ga$-orbits on $X$. Thus, $f$ is orbit-equivariant.

    Conversely, if $f$ is orbit-equivariant, then by definition the latter formula holds. Since $f(e^{t D_X} x) = e^{t D_X} f(x)$, the equality of coefficients of $t$ gives us $D_X f(x) = \Phi(x) f^{*}(D_Z z)$, $\Phi(x) \in \Ker D_X$.
\end{proof}

\begin{corollary}
    \begin{enumerate}
        \item A non-degenerate orbit-preserving morphism $g: Y \rightarrow Z$ has an open set $U_Y \subseteq Y$ such that $g$ maps $\Ga$-orbits surjectively on $U_Y$.
        \item A non-degenerate orbit-equivariant morphism $f: X \rightarrow Z$ has a principal open $X_{\Phi}$ such that the restriction $f: X_\Phi \rightarrow Z$ is $\Ga$-equivariant.
    \end{enumerate}
\end{corollary}

\begin{proposition}\label{proposition_orbit_morphisms_diagram}
    Consider $\Ga$-actions on $X, Y, Z$ and the commutative diagram
    \[
    \begin{tikzcd}[sep=large]
    \Fiber \arrow{r}{\pi_X} \arrow{d}{\pi_Y} & X \arrow{d}{f} \\
    Y \arrow{r}{g} & Z
    \end{tikzcd}
    \]
    
    \begin{enumerate}
        \item If relative to these actions $f$ is orbit-equivariant and $g$ is orbit-preserving, then a $\Ga$-action on $\Fiber$ exists that makes both $(f, g)$ and $\pi_X$ orbit-preserving, and $\pi_Y$ orbit-equivariant.
        \item If relative to these actions $f$ and $g$ are orbit-equivariant, then a $\Ga$-action on $\Fiber$ exists that makes $(f, g), \pi_X$ and $\pi_Y$ orbit-equivariant.
    \end{enumerate}
\end{proposition}

\begin{remark}
    Consider the first case. By proposition \ref{proposition_orbit_preserving_criteria} for corresponding LNDs $D_X, D_Y, D_Z$ 
    \[
    D_X f(x) = \Phi(x) f^{*}(D_Z z), \;\; \Phi(x) \in \Ker D_X,
    \]
    \[
    F_1(y) D_Y g(y) = F_2(y) g^{*}(D_Z z), \;\; F_1(y) \in \Ker D_Y.
    \]
    By taking an extended LND $D = F_2(y) D_X + \Phi(x) F_1(y) D_Y$ on $\Fiber$, we see that
    \[
    D x = F_2(y) D_X x, \;\;\;\; D y = \Phi(x) F_1(y) D_Y y, 
    \]
    where $\Phi(x) F_1(y) \in \Ker D$. Therefore, the same proposition \ref{proposition_orbit_preserving_criteria} implies that $\pi_X$ is orbit-preserving and $\pi_Y$ is orbit-equivariant. Since
    \[
    D f(x) = F_2(y) D_X f(x) = F_2(y) \Phi(x) f^{*}(D_Z z),
    \]
    $(f, g)$ is orbit-preserving.

    In a similar way the second statement can be proved.
\end{remark}

Let us introduce $\Ga$-generated groups that are inspired by the proposition \ref{proposition_orbit_preserving_criteria}. They will be used throughout the paper.

\begin{definition}
    Consider morphism $f: X \rightarrow Z$ and the $\Ga$-action on $Z$ that corresponds to a nonzero $D_Z \in \LND(Z)$.

    By $\SAut(X, f, D_Z)_{pre}$ we denote the group generated by all $D_X \in \LND(X)$ satisfying $D_X f(x) = \Phi(x) f^{*}(D_Z z)$ for some $\Phi(x) \in \KK[X]$. Corresponding $\Ga$-actions make $f$ orbit-preserving. Conversely, for each $D_X \in \LND(X)$ whose orbits are preserved under $f$, the generating family of $\SAut(X, f, D_Z)_{pre}$ has a replica of $D_X$ (but not necessarily $D_X$ itself due to proposition \ref{proposition_orbit_preserving_criteria}).
    
    By $\SAut(X, f, D_Z)_{eq}$ we denote the group generated by all $D_X \in \LND(X)$ satisfying $D_X f(x) = \Phi(x) f^{*}(D_Z z)$ for some $\Phi(x) \in \Ker D_X$. Corresponding $\Ga$-actions are exactly the $\Ga$-actions that make $f$ orbit-equivariant.

    Each $\SAut(X, f, D_Z)_{pre}$ and $\SAut(X, f, D_Z)_{eq}$ has the subgroup $\Kf$. It is generated by all $D_X$ such that $D_X f(x) = 0$. Obviously, such LNDs are the same ones for which $f$ is a degenerate orbit-preserving morphism.
\end{definition}

\begin{lemma}\label{lemma_Kf_conjugations}
    $\Kf$ acts on $\SAut(X, f, D_Z)_{pre}$ and $\SAut(X, f, D_Z)_{eq}$ by conjugations.
\end{lemma}

\begin{proof}
    Each $g \in \Kf$ gives $g f(x) = f(x)$. Recalling that $\hat{D}_X = g D_X g^{-1}$ is also an LND on $X$, we yield
    \[
    \hat{D}_X f(x) = g D_X f(x) = g \, \Phi(x) f^{*}(D_Z z).
    \]
    If $\Phi(x) \in \Ker D_X$, then $g \, \Phi(x) \in \Ker \hat{D}_X$.
\end{proof}

\begin{definition}
    Groups $\SAut(X, f, D_Z)_{pre}$ for all nonzero $D_Z \in \LND(Z)$ generate $\SAut(X, f)_{pre}$, the group of \textit{special automorphisms with $f$-preserved orbits}.

    Groups $\SAut(X, f, D_Z)_{eq}$ for all nonzero $D_Z \in \LND(Z)$ generate $\SAut(X, f)_{eq}$, the group of \textit{special automorphisms with $f$-equivariant orbits}
\end{definition}

Proposition \ref{proposition_orbit_morphisms_diagram} implies that the group of extended LNDs $\SAut(\Fiber)_{ext}$ is a subgroup of $\SAut(\Fiber, (f, g))_{pre}$. 

Note that we will often omit morphisms in the notation of groups above assuming they are known from the context.

\subsection{Orbits of extended $\Ga$-actions}\label{ssec_fiber_product_Ga_orbits}

\begin{proposition}\label{proposition_extended_orbit_structure}
    Let $D = \Phi(x) D_Y + F(y) D_X$ be an extended LND with $\Phi(x) \in \Ker D_X$ and $P = (P_x, P_y)$ be a point of $X \times_Z Y$. Then the orbit $e^{\KK D} \ldotp P$ is

    \begin{itemize}
        \item $(e^{\KK D_X} \ldotp P_x) \times_Z (e^{\KK D_Y} \ldotp P_y)$ if $\Phi(P_x) \neq 0$ and $\exists N: \, D_Y^N F(P_y) \neq 0$
        \item $(e^{\KK D_X} \ldotp P_x) \times_Z P_y$ if $\Phi(P_x) = 0$ and $F(P_y) \neq 0$
        \item $P_x \times_Z (e^{\KK D_Y} \ldotp P_y)$ if $\Phi(x) \neq 0$ and $\forall N: \, D_Y^N F(P_y) = 0$
        \item $P$ if $\Phi(P_x) = 0$ and $F(P_y) = 0$.
    \end{itemize}

    In particular, $\pi_X(e^{\KK D} \ldotp P) \subseteq e^{\KK D_X} \ldotp P_x$ and $\pi_Y(e^{\KK D} \ldotp P) \subseteq e^{\KK D_Y} \ldotp P_y$.
\end{proposition}

\begin{proof}
    Since $D \, x = F(y) D_X x$, lemma \ref{lemma_orbit_preserving_morphism} says that projection $\pi_X$ is an orbit-preserving morphism relative to $D$ and $D_X$. It maps $e^{\KK D} \ldotp P$ \textit{onto} $e^{\KK D_X} \ldotp P_x$ when there is a nonnegative $N$ such that
    \[
    D^N F(P) = \Phi^N(P_x) D_Y^N F(P_y) \neq 0.
    \]
    Otherwise it maps the orbit to a single point $P_x$.

    Similarly, $D \, y = \Phi(x) D_Y y$ but $\Phi(x)$ is in the kernel of $D$. Therefore, $\pi_Y$ is an orbit-equivariant morphism, which maps $e^{\KK D} \ldotp P$ \textit{onto} $e^{\KK D_Y} \ldotp P_y$ when $\Phi(P_x) \neq 0$. Otherwise the image is $P_y$. Both conditions on $\Phi^N(P_x) D_Y^N F(P_y)$ and $\Phi(P_x)$ distinguish four cases that are in the statement of the lemma.
\end{proof}

\begin{corollary}\label{corollary_nice_projection}
    Let $D = \Phi(x) D_Y + F(y) D_X$ be an extended LND and $P = (P_x, P_y)$ be a point of $X \times_Z Y$. If one of the following conditions holds

    \begin{itemize}
        \item $\Phi(x) \in \Ker D_X$, $\Phi(P_x) \neq 0$ and $\exists N: \, D_Y^N F(P_y) \neq 0$
        \item $\Phi(x) \in \Ker D_X$, $\Phi(P_x) = 0$ and $F(P_y) \neq 0$
        \item $F(y) \in \Ker D_Y$ and $F(P_y) \neq 0$
    \end{itemize}

    then $\pi_X (e^{\KK D} \ldotp P) = e^{\KK D_X} \ldotp P_x$. In particular, it is enough to require $F(P_y) \neq 0$.
\end{corollary}

Proposition \ref{proposition_extended_orbit_structure} serves as a starting point for studying orbits of extended $\Ga$-actions on $\Fiber$ by considering their projections to $X$ and $Y$. Current subsection develops this approach. We begin with the following definition inspired by corollary \ref{corollary_nice_projection}.

\begin{definition}\label{definition_saut_x_p}
    For a point $P_y \in Y$ we define the family $\mathcal{N}_{X, P_y}$ of $D_X \in \LND(X)$ that admit an extended LND $D = \Phi(x) D_Y + F(y) D_X$ with condition $F(P_y) \neq 0$. Equivalently,
    \begin{itemize}
        \item If $D_X f(x) = 0$, then $\mathcal{N}_{X, P_y}$ includes $D = D_X$.
        \item Let there exist $D_Y$ such that $D_Y g(y) = F(y) g^{*}(D_Z z)$, $F(y) \in \Ker D_Y$ and $F(P_y) \neq 0$. Then $\mathcal{N}_{X, P_y}$ includes all $D_X$ for which $D_X f(x) = \Phi(x) f^{*}(D_Z z)$.
        \item Let there exist $D_Y$ such that $D_Y g(y) = F(y) g^{*}(D_Z z)$ and $F(P_y) \neq 0$. Then $\mathcal{N}_{X, P_y}$ includes all $D_X$ for which $D_X f(x) = \Phi(x) f^{*}(D_Z z)$, $\Phi(x) \in \Ker D_X$.
    \end{itemize}
    This family generates the group that we denote by $\SAut(X, P_y)_{pre} = \langle \mathcal{N}_{X, P_y} \rangle$.
\end{definition}

\begin{remark}
    Due to corollary \ref{corollary_nice_projection}, for every $D_X \in \mathcal{N}_{X, P_y}$ and $P_x \in f^{-1}(g(P_y))$
    \[
    e^{\KK D_X} \ldotp P_x = \pi_X(e^{\KK D} \ldotp (P_x, P_y))
    \]
    for some extended LND $D$.
\end{remark}

In the following lemmas, for a given $P \in \Fiber$, we distinguish two orbits
\[
\mathcal{O} = \SAut(\Fiber)_{ext} \ldotp P, \;\;\;\; \mathcal{O}_{X} = \SAut(X, P_y)_{pre} \ldotp P_x.
\]

\begin{lemma}\label{lemma_saut_x_p_orbit}
    $\pi_X(\mathcal{O})$ contains an open subset of $\mathcal{O}_X$.
\end{lemma}

\begin{proof}
    Since $\SAut(X, P_y)_{pre}$ is an algebraically $\Ga$-generated group, there exist (not necessarily distinct) $D_{X, 1}, \dots, D_{X, n} \in \mathcal{N}_{X, P_y}$ such that
    \[
    \mathcal{O}_X = (e^{\KK D_{X, n}} \cdot \dots e^{\KK D_{X, 1}}) \ldotp P_x.
    \]
    By definition, there is an extension $D_i = F_i(y) D_{X, i} + \Phi_i(x) D_{Y, i}$ of each $D_{X, i}$ satisfying $F_i(P_y) \neq 0$. We may shrink the orbit $\mathcal{O}$ by assuming it is $\langle D_1, \dots, D_n \rangle \ldotp P$.
    
    By virtue of proposition \ref{proposition_extended_orbit_structure}, there is an inclusion $\pi_X(\mathcal{O}) \subseteq \mathcal{O}_X$. We claim that the closures of $\pi_X(\mathcal{O})$ and $\mathcal{O}_X$ in $X$ coincide. This implies that $\pi_X: \mathcal{O} \rightarrow \overline{\mathcal{O}_X}$ is dominant and hence the image $\pi_X(\mathcal{O})$ contains an open subset of $\overline{\mathcal{O}_X}$. Since $\mathcal{O}_X$ is locally closed, $\pi_X(\mathcal{O})$ contains an open subset of $\mathcal{O}_X$.

    Indeed, if $\overline{\pi_X(\mathcal{O})} = \VV(h_1(x), \dots, h_s(x))$, then $\mathcal{O} \subseteq \VV(h_1(x), \dots, h_s(x))$ and
    \[
    (D_{i_k} \dots D_{i_1} h_j)(P) = 0, \;\; j = 1, \dots, s
    \]
    whatever the sequence of not necessarily distinct LNDs $D_{i_k}, \dots, D_{i_1}$. Let us fix $h_1(x)$. We will prove by induction that a similar relation holds
    \[
    (D_{X, i_k} \dots D_{X, i_1} h_1)(P_x) = 0
    \]
    for any sequence of LNDs $D_{X, i_k}, \dots, D_{X, i_1}$. This implies $\mathcal{O}_X \subseteq \VV(h_1(x), \dots, h_s(x))$, hence yielding the equality of closures.

    In the base case of $k = 1$ there is $(D_{i_1} h_1)(P) = F_{i_1}(P_y) (D_{X, i_1} h_1)(P_x) = 0$ which implies $(D_{X, i_1} h_1)(P_x) = 0$. Now, assume that the induction statement holds for all $k < r$. Then for any sequence of $D_{i_r}, \dots, D_{i_1}$
    \[
    (D_{i_r} \dots D_{i_1} h_1)(P) = F_{i_r}(P_y) \dots F_{i_1}(P_y) (D_{X, i_r} \dots D_{X, i_1} h_1)(P_x) = 0.
    \]
    Indeed, all the other summands of this expression are of the form
    \[
    q(P_x, P_y) (D_{X, j_k} \dots D_{X, j_1} h_1)(P_x)
    \]
    for $k < r$, so they vanish. Recalling that all $F_{i_r}(P_y), \dots, F_{i_1}(P_y)$ are nonzero, we get
    \[
    (D_{X, i_r} \dots D_{X, i_1} h_1)(P_x) = 0.
    \]
\end{proof}

\begin{lemma}\label{lemma_saut_x_p_subvariety}
    Let $\tilde{X}$ be a closed subvariety of $X$ and $U$ be an open subset of $\Fiber$. For a given $P \in (\tilde{X} \times_Z Y) \cap U$, assume that the orbit $\mathcal{O}_X$ has a point outside of $\tilde{X}$. Then there exists an automorphism $\phi \in \SAut(\Fiber)_{ext}$ such that $\phi(P) \in U \setminus (\tilde{X} \times_Z Y)$.
\end{lemma}

\begin{proof}
    If we assume that there is no $\phi \in \SAut(\Fiber)_{ext}$ such that $\phi(P) \notin (\tilde{X} \times_Z Y)$, then $\pi_x(\mathcal{O}) \subseteq \tilde{X}$. By lemma \ref{lemma_saut_x_p_orbit} $\pi_x(\mathcal{O})$ contains an open subset of $\mathcal{O}_X$. Therefore, the whole $\mathcal{O}_X$ is contained in $\tilde{X}$ which leads to a contradiction with the condition of the lemma.
    
    The intersection $U \cap \mathcal{O}$ contains $P$. On the other hand, $((X \setminus \tilde{X}) \times_Z Y) \cap \mathcal{O}$ is nonzero. Both intersections form open subsets of irreducible $\overline{\mathcal{O}}$, and hence $U \cap ((X \setminus \tilde{X}) \times_Z Y) \cap \mathcal{O}$ is nonzero.
\end{proof}

\begin{remark}
    Since $\SAut(X, P_y)$ depends on $P_y \in Y$, even if
    \[
    \SAut(X, P_y)_{pre} \ldotp P_x \subseteq \tilde{X},
    \]
    there still can exist such $Q \in \mathcal{O}$ that
    \[
    \SAut(X, Q_y)_{pre} \ldotp Q_x \subsetneq \tilde{X},
    \]
    and the conditions of the lemma will be satisfied.
\end{remark}

\begin{lemma}\label{lemma_saut_dz_orbit}
    For a given point $P \in \Fiber$, let there be $\widehat{D}_X \in \LND(x)$, $\widehat{D}_Y \in \LND(Y)$ and $D_Z \in \LND(Z)$ such that
    \[
    \widehat{D}_X f(x) = \widehat{\Phi}(x) f^{*}(D_Z z), \;\; \widehat{\Phi}(x) \in \Ker D_X, \;\; \widehat{\Phi}(P_x) \neq 0,
    \]
    \[
    \widehat{D}_Y g(y) = \widehat{F}(y) g^{*}(D_Z z), \;\; \widehat{F}(P_y) \neq 0.
    \]
    Then $\mathcal{O}$ contains
    \[
    U_X \times_Z (\SAut(Y, D_Z)_{pre} \ldotp P_y),
    \]
    where $U_X$ is an open subset of $\SAut(X, D_Z)_{eq} \ldotp P_x$. If, in addition, it is known that $\widehat{F}(y) \in \Ker D_Y$, then $U_X$ can be chosen as an open subset of $\SAut(X, D_Z)_{pre} \ldotp P_x$.
\end{lemma}

\begin{proof}
    Let us denote the orbit $\SAut(Y, D_Z)_{pre} \ldotp P_y$ by $\mathcal{O}_{Y, D_Z}$. By $\mathcal{O}_{X, D_Z}$ we denote $\SAut(X, D_Z)_{eq} \ldotp P_x$ in the first case and by $\SAut(X, D_Z)_{pre} \ldotp P_x$ in the second one.

    Consider family $\mathcal{N}_1$ that includes all LNDs $D = \widehat{F}(y) D_X + \Phi(x) \widehat{D}_Y$ that are extended along $D_Z$. In the first case of the lemma we assume $\Phi(x) \in \Ker D_X$. In the second one we have $\widehat{F}(y) \in \Ker D_Y$, and hence $\Phi(x)$ can be arbitrary. $\mathcal{N}_1$ generates the group whose orbit is denoted by $\mathcal{O}_1 = \langle \mathcal{N}_1 \rangle \ldotp P$. It is easy to see that $\pi_Y(\mathcal{O}_1) = \exp(\KK \widehat{D}_Y) \ldotp P_y$, while the other projection $\pi_X(\mathcal{O}_1)$ contains an open subset $U_X$ of $\mathcal{O}_{X, D_Z}$. This observation can be proved in a similar to lemma \ref{lemma_saut_x_p_orbit} way. We also shrink $U_X$ to an open subset whose points satisfy $\widehat{\Phi}(x) \neq 0$.

    Now consider family $\mathcal{N}_2$ that includes all LNDs $D = F(y) \widehat{D}_X + \widehat{\Phi}(x) D_Y$ that are extended along $D_Z$. The corresponding orbit is $\mathcal{O}_2 = \langle \mathcal{N}_2 \rangle \ldotp P$ with a projection satisfying $\pi_X(\mathcal{O}_2) = \exp(\KK \widehat{D}_X) \ldotp P_x$. However, the other projection $\pi_Y(\mathcal{O}_2)$ contains not just an open subset but the whole orbit $\mathcal{O}_{Y, D_Z}$. Indeed, $\Phi(x)$ is constant on $\mathcal{O}_2$ and equals $\Phi(P_x)$ that is nonzero. Thus, for any $Q \in \mathcal{O}_2$ and $D \in \mathcal{N}_2$
    \[
    \pi_Y(e^{\KK D} \ldotp Q) = e^{\KK D_Y} \ldotp Q_y.
    \]
    This implies surjectivity of $\pi_Y: \mathcal{O}_2 \rightarrow \mathcal{O}_{Y, D_Z}$.

    Choose any point $R \in U_X \times_Z \mathcal{O}_{Y, D_Z}$. For a given $P \in \Fiber$, there is an automorphism $\phi \in \langle \mathcal{N}_1 \rangle$ such that $\phi(P) = Q$ and $Q_x = R_x$. Note that $\widehat{\Phi}(Q_x)$ is nonzero for $Q_x \in U_X$. Recalling definition of $\mathcal{N}_1$, we also get $Q_y \in \exp(\KK \widehat{D}_Y) \ldotp P_y$. Both facts yield that projection $\pi_Y(\langle \mathcal{N}_2 \rangle \ldotp Q)$ contains the orbit
    \[
    \SAut(Y, D_Z)_{pre} \ldotp Q_y = \SAut(Y, D_Z)_{pre} \ldotp P_y \equiv \mathcal{O}_{Y, D_Z}.
    \]
    But $R_y \in \mathcal{O}_{Y, D_Z}$, and hence there is an automorphism $\psi \in \langle \mathcal{N}_2 \rangle$ such that $\psi(Q) = R^{'}$ and $R^{'}_y = R_y$. Finally, note that definition of $\mathcal{N}_2$ and of the fiber product yields
    \[
    R^{'}_x \in (\exp(\KK \widehat{D}_X) \ldotp R_x), \; \text{and} \; f(R^{'}_x) = g(R_y) = f(R_x).
    \]
    However, $f$ is an orbit-equivariant morphism relative to $\widehat{D}_X$ and $D_Z$. It arranges an isomophism $f: \exp(\KK \widehat{D}_X) \ldotp R_x \rightarrow \exp(\KK D_Z) \ldotp f(R_x)$. Then $R^{'}_x = R_x$ and $R$ coincide with $R^{'} = (\psi \circ \phi)(P)$.
\end{proof}

\subsection{Field Makar--Limanov invariant}\label{ssec_fiber_product_FML}

Henceforth, the fiber product $\Fiber$ is assumed to be irreducible.

\begin{lemma}\label{lemma_extended_LND_kernel}
    Under conditions of the lemma \ref{lemma_c_construction_fiber_product}, the kernel of an extended LND $D$ of the form $F(y) D_X + \Phi(x) D_Y$ is
    \[
    \Quot(\Ker D) = \Quot(\Ker D_X) \otimes_{\Quot(\Ker D_Z)} \Quot(\Ker D_Y).
    \]
\end{lemma}

\begin{proof}
    Without loss of generality, we assume $\Phi(x) \in \Ker D_X$. Then a local slice $r$ of $D_Y$ must be a local slice of $D$. Indeed,
    \[
    D r = \Phi(x) D_Y r \in \Ker D_X \cap \Ker D_Y \subseteq \Ker D
    \]
    and $\Phi(x) D_Y r \neq 0$ due to irreducibility of $\Fiber$. Using this $r$, we will deduce the formula for $\Quot(\Ker D)$ using the equality (see corollary \ref{corollary_quot_kernel_Dixmier})
    \[
    \Quot(\Ker D) = \Quot(\pi_{D, r}(\KK[\Fiber]))
    \]
    for the Dixmier map
    \[
    \pi_{D, r}(h) = \sum_{i \geq 0} \frac{(-1)^i}{i!} D^i(h) \frac{r^i}{(D r)^i}.
    \]
    Let us remind that $\pi_{D, r}(h)$ maps $\KK[\Fiber]$ to its localization $\KK[\Fiber]_{Dr}$.

    We start by calculating the image of an element $h(y) \in \KK[\Fiber]$:
    \[
    \pi_{D, r}(h(y)) = \sum_{i \geq 0} \frac{(-1)^i}{i!} \Phi^i(x) D_Y^i (h(y)) \frac{r^i}{(\Phi(x) D_Y r)^i} =
    \]
    \[
    = \sum_{i \geq 0} \frac{(-1)^i}{i!} D_Y^i (h(y)) \frac{r^i}{(D_Y r)^i} = \pi_{D_Y, r}(h(y)).
    \]
    The equality $\Quot(\pi_{D_Y, r}(\KK[Y])) = \Quot(\Ker D_Y)$ yields
    \[
    \pi_{D, r}(h(y)) = \pi_{D_Y, r}(h(y)) \in \Quot(\Ker D_Y).
    \]

    Let us compute the image of $h(x) \in \KK[\Fiber]$ now. As it was mentioned in the corollary \ref{corollary_c_construction_polynomial}, for any $L(z) \in \KK[Z]$ the equality on degrees $\deg_{D_Z} L(z) = \deg_{D_X} L(f(x))$ holds. Therefore, by choosing a local slice $L(z)$ of $D_Z$, we immediately obtain a local slice $s = L(f(x))$ of $D_X$. According to (b) of the principle \ref{principle_11_Dixmier},
    \[
    \KKX_{D_X s} = (\Ker D_X)_{D_X s}[s].
    \]
    Thus, any element $h(x)$, multiplied by some power $N$ of the $D_X s$, can be represented in the form
    \[
    (D_X s)^N h(x) = \sum_{j \geq 0} a_j(x) s^j
    \]
    with coefficients $a_j(x)$ from $\Ker D_X$. Mapping both sides of this representation by the Dixmier map, we come to
    \[
    (D_X s)^N \pi_{D, r}(h(x)) = \sum_{j \geq 0} a_j(x) (\pi_{D, r}(s))^j.
    \]
    On the other hand, $s = L(f(x)) = L(g(y))$ in the algebra $\KK[\Fiber]$. Hence $\pi_{D, r}(s) \in \Quot(\Ker D_Y)$.

    Bringing everything together, we see that the algebra $\pi_{D, r}(\KK[\Fiber])$ is contained in the tensor product $\Quot(\Ker D_X) \otimes \Quot(\Ker D_Y)$ with relations
    \[
    R = \{a f^{*}(c) \otimes b - a \otimes b g^{*}(c) \mid a \in \Quot(\Ker D_X), b \in \Quot(\Ker D_Y), c \in C \},
    \]
    where $C$ is the common preimage under morphisms $f^{*}$ and $g^{*}$:
    \[
    C = (f^{*})^{-1}(\Quot(\Ker D_X)) \cap (g^{*})^{-1}(\Quot(\Ker D_Y)).
    \]
    These relations $R$ are inherited from the relations of the tensor product $\KK(\Fiber) = \KK(X) \otimes_{\KK(Z)} \KK(Y)$. Corollary \ref{corollary_c_construction_kernel} gives us $C = \Quot(\Ker D_Z)$. Hence the inclusion
    \[
    \Quot(\Ker D) = \Quot(\pi_{D, r}(\KK[\Fiber])) \subseteq (\Quot(\Ker D_X) \otimes \Quot(\Ker D_Y)) / R \cong
    \]
    \[
    \cong \Quot(\Ker D_X) \otimes_{\Quot(\Ker D_Z)} \Quot(\Ker D_Y).
    \]
    The converse inclusion is obvious.
\end{proof}

\begin{remark}
    Note that if $D_X f(x) = 0$, then the extended LND is $D = D_X$ and its kernel is
    \[
    \Quot(\Ker D) = \Quot(\Ker D_X) \otimes_{\KK(Z)} \KK(Y).
    \]
\end{remark}

\begin{corollary}\label{corollary_spec_quot_ker}
    For an extended LND $D$:
    \[
    \Spec \Quot(\Ker D) = \Spec \Quot(\Ker D_X) \otimes_{\Spec \Quot(\Ker D_Z)} \Spec \Quot(\Ker D_Y).
    \]
\end{corollary}

The spectrum of the kernel of an LND is an affine scheme. However, it is not necessarily an affine variety since the kernel might be not finitely generated.

If $\Ker D_X$, $\Ker D_Y$ and $\Ker D_Z$ are finitely generated, then so is $\Ker D$. We would like to point out that in this case, under certain conditions, one can lift an LND of $\Ker D$ to an LND of $\KK[\Fiber]$. This is called the \textit{Bhatwadekar’s technique} and it was thoroughly studied in the paper \cite{Non-cancellative} for $m$-suspensions. Since $m$-suspensions are a particular case of the fiber products $X \times_{\Affine} \Affine^m$, we assume that applying Bhatwadekar’s technique for the fiber product of the corollary \ref{corollary_spec_quot_ker} will give fruitful results.

\begin{theorem}\label{theorem_fiber_product_FML}
    \[
    \FML(\Fiber) \subseteq \bigcap_{D_Z \in \LND(Z)} P(D_Z),
    \]
    where the intersection iterates over all $D_Z \in \LND(Z)$ that admit an LND $D = F(y) D_X + \Phi(x) D_Y$ extended along $D_Z$. The subfield $P(D_Z)$ corresponds to the intersection of $\Quot (\Ker D)$ for the particular $D_Z$ and can be defined in the following way.

    \begin{enumerate}
        \item If there is $D$ with $\Phi(x) \in \Ker D_X$, then
        \[
        P(D_Z) = \KK(X)^{\SAut(X, D_Z)_{eq}} \otimes_{\Quot(\Ker D_Z)} \KK(Y)^{\SAut(Y, D_Z)_{pre}}.
        \]
        \item If there is $D$ with $F(y) \in \Ker D_Y$, then
        \[
        P(D_Z) = \KK(X)^{\SAut(X, D_Z)_{pre}} \otimes_{\Quot(\Ker D_Z)} \KK(Y)^{\SAut(Y, D_Z)_{eq}}.
        \]
        \item If there is $D$ with $\Phi(x) \in \Ker D_X$ and $F(y) \in \Ker D_Y$, then
        \[
        P(D_Z) = \KK(X)^{\SAut(X, D_Z)_{pre}} \otimes_{\Quot(\Ker D_Z)} \KK(Y)^{\SAut(Y, D_Z)_{pre}}.
        \]
    \end{enumerate}
\end{theorem}

\begin{proof}
    It suffice to calculate $P(D_Z)$ in the first case. Others will follow from it.

    Let $\SAut(X, D_Z)_{eq}^{'}$ be the group generated by all $D_X \in \LND(X)$ such that $D_X f(x) = \Phi(x) f^{*}(D_Z z)$ for \textit{nonzero} $\Phi(x) \in \Ker D_X$. Similarly, we define $\SAut(Y, D_Z)_{pre}^{'}$ as the group generated by all $D_Y \in \LND(Y)$ such that $D_Y g(y) = F(y) g^{*}(D_Z z)$ for nonzero $F(y)$.

    Note that $P(D_Z)$ can be represented as the intersection of two subfields $P_1(D_Z) \cap P_2(D_Z)$, where the first one corresponds to $D = D_X$ and $D = D_Y$
    \[
    \left(\KK(X)^{\operatorname{K}(X, f)} \otimes_{\KK(Z)} \KK(Y)\right) \cap \left(\KK(X) \otimes_{\KK(Z)} \KK(Y)^{\operatorname{K}(Y, g)}\right) = \left(\KK(X)^{\Kf} \otimes_{\KK(Z)} \KK(Y)^{\Kg}\right),
    \]
    while the second one corresponds to $D = F(y) D_X + \Phi(x) D_Y$ with nonzero $F(y)$ and $\Phi(x)$.
    \[
    \KK(X)^{\SAut(X, D_Z)_{eq}^{'}} \otimes_{\Quot(\Ker D_Z)} \KK(Y)^{\SAut(Y, D_Z)_{pre}^{'}}.
    \]

    Recall that $\Kf$ acts on $\SAut(X, D_Z)_{eq}$ by conjugations. In the same way it acts on $\SAut(X, D_Z)_{eq}^{'}$. Since conjugated LND $g D_X g^{-1}$ for $g \in \Kf$ has the kernel $\Ker (g D_X g^{-1}) = g (\Ker D_X)$, this implies that $\KK(X)^{\SAut(X, \, D_Z)_{eq}^{'}}$ is $\Kf$-stable.

    Let us take an element $c$ of the intersection, for which we have
    \[
    c = \sum_i a_i(x) b_i(y) \in \KK(X)^{\Kf} \otimes_{\KK(Z)} \KK(Y)^{\Kg},
    \]
    where $a_i(x) \in \KK(X)^{\SAut(X, D_Z)_{eq}^{'}}$ and $b_i(y) \in \KK(Y)^{\SAut(Y, D_Z)_{pre}^{'}}$. All $b_i$ are considered to be $\Quot(\Ker D_Z)$-linearly independent. Take $D_X$ such that $D_X f(x) = 0$, and apply an extended LND $D = D_X$ to $c$:
    \[
    \sum_i (D_X a_i(x)) b_i(y) = 0 \in \KK(X)^{\SAut(X, D_Z)_{eq}^{'}} \otimes_{\Quot(\Ker D_Z)} \KK(Y)^{\SAut(Y, D_Z)_{pre}^{'}}.
    \]
    We yield $D_X a_i(x) \in \KK(X)^{\SAut(X, D_Z)_{eq}^{'}}$ due to $\Kf$-stability. Linear independence of $b_i$ over the field $\Quot(\Ker D_Z)$ gives us the final conditions: $D_X a_i(x) = 0$ for all $i$. Therefore,
    \[
    a_i(x) \in \KK(X)^{\SAut(X, D_Z)_{eq}^{'}} \cap \KK(X)^{\Kf} = \KK(X)^{\SAut(X, D_Z)_{eq}}.
    \]
    All that is left is to apply the same reasoning to $Y$. Let us notice that $\Kf$ and $\Kg$ can be trivial.
\end{proof}

\section{Fiber product over affine line}\label{sec_fiber_product_affine}

For $\FiberK$ with $Z = \Affine$ and $D_Z = \frac{d}{dz}$ conditions of lemma \ref{lemma_c_construction_fiber_product} are
\begin{enumerate}
    \item $D_X f(x) = 0$ for $D = D_X$.
    \item $D_X^2 f(x) = 0, \, D_X f(x) \neq 0$ for $D = (D_Y g) D_X + (D_X f) D_Y$.
\end{enumerate}
So we naturally assume that $f$ is a local slice of $X$ throughout this section. $g$ is considered to be dominant, which in case of $Z = \Affine$ is the same as $g(y) \in \KK[Y] \setminus \KK$.

\begin{definition}
    We denote the group $\SAut\left(X, f, \frac{d}{dz}\right)_{eq}$ by $\LS(X, f)$ and call it \textit{the group of the local slice $f$}. It is generated by all $D_X \in \LND(X)$ such that $D_X^2(f) = 0$.
\end{definition}

For $Z = \Affine$ the groups mentioned in the section \ref{sec_fiber_product} are as follows
\begin{enumerate}
    \item $\SAut(X)_{eq} = \SAut\left(X, f, \frac{d}{dz}\right)_{eq} \equiv \LS(X, f)$ since $Z$ has only one LND $\frac{d}{dz}$ up to multiplication by a constant.
    \item $\SAut(X)_{pre} = \SAut(X)$ since there is no restriction on $D_X f(x)$.
\end{enumerate}

\subsection{Field Makar--Limanov invariant and generic flexibility}\label{ssec_fiber_product_affine_FML_gen_flexibility}

Under our new notation, we obtain the next proposition, which is a direct corollary of the theorem \ref{theorem_fiber_product_FML}.

\begin{proposition}\label{proposition_fiber_affine_FML}
    If $f(x) \in \KK[X]$ is a local slice of $X$, then:
    \[
    \FML(\FiberK) \subseteq \KK(X)^{\LS(X, f)} \otimes_{\KK} \FML(Y).
    \]
    Additionally, if $g(y) \in \KK[Y]$ is a local slice of $Y$ as well, then
    \[
    \FML(\FiberK) \subseteq \FML(X) \otimes_{\KK} \FML(Y).
    \]
\end{proposition}


\begin{proposition}\label{proposition_fiber_affine_gen_flex}
    Let $\FiberK$ be irreducible.

    \begin{enumerate}
        \item If $X$ is generically $\LS(X, f)$-flexible and $Y$ is generically flexible then $\FiberK$ is generically flexible.
        \item If $X$ and $Y$ are generically flexible with local slices $f$ and $g$ respectively, then $\FiberK$ is generically flexible. Moreover, any local slice $h$ of $Y$ is a local slice of $\FiberK$.
        \item Let $h$ be a local slice of $Y$. If $X$ is generically $\LS(X, f)$-flexible and $Y$ is generically $\LS(Y, h)$-flexible, then $\FiberK$ is generically $\LS(\FiberK, h)$-flexible.
    \end{enumerate}
\end{proposition}

\begin{proof}
    Everywhere generical flexibility of $\FiberK$ follows from proposition \ref{proposition_fiber_affine_FML}.
    
    In the second case, there exists $\widehat{D}_X \in \LND(X)$ and $\widehat{D}_Y \in \LND(Y)$ that admit local slices $f$ and $h$ respectively. It is easy to check that $h$ is a local slice of $\widehat{D} = (\widehat{D}_Y g(y)) \widehat{D}_X + (\widehat{D}_X f(x)) \widehat{D}_Y$.
    
    In the third case, there are extended LNDs of the form $D = (D_Y g(y)) D_X + (D_X f(x)) D_Y$ for $D_X$ admitting a local slice $f$ and $D_Y$ being an arbitrary LND of $Y$. Let us choose only $D_Y$ that admit a local slice $h$. It is easy to see that $h$ will be a local slice for such extended LNDs. Moreover, the intersection of kernels of all such LNDs yields
    \[
    \FML(\FiberK)^{\LS(\FiberK, h)} \subseteq \KK(X)^{\LS(X, f)} \otimes_{\KK} \KK(Y)^{\LS(Y, h)}.
    \]
    Therefore, $\FiberK$ is generically $\LS(\FiberK, h)$-flexible.
\end{proof}

\subsection{Generic $\LS(X, f)$-flexibility}\label{ssec_fiber_product_affine_LS_flexibility}

The most basic example of $\LS(X, f)$-flexible variety is an affine space $X = \Affine^m$ with a nonconstant function $f(x)$ that has degree at most one relative to each variable $x_i$:
\[
f(x_1, \dots, x_m) = c + \sum_{1 \leq i \leq m} c_i x_i + \sum_{1 \leq i < j \leq m} c_{ij} x_i x_j + \dots + c_{1,2,\dots,m} x_1 \dots x_m.
\]
Indeed, it is easy to check that $f(x)$ is a local slice of each derivation $\partial_{x_i}$.

New examples of generic $\LS(X, f)$-flexibility can be constructed by using the third case of proposition \ref{proposition_fiber_affine_gen_flex}. For instance, Danielewski variety $W = \VV(xy - p(z))$ with a nonconstant $p(z)$ is the fiber product $\FiberK$ of $X = \Affine^2$ and $Y = \Affine$. Here $X$ is generically $\LS(X, xy)$-flexible and $Y$ is generically $\LS(Y, z)$-flexible. Thus, $W$ is generically $\LS(W, z)$-flexible. In fact, one can check that it is even $\LS(W, z)$-flexible. In a similar way, we construct a class of generically $\LS(X, f)$-flexible varieties.

\begin{proposition}
    Let $X^{(0)} = \Affine^{m}$ with a regular function $h$ having degree at most one relative to each variable. Let there be a sequence of varieties $X^{(k + 1)} = X^{(k)} \times_{\Affine} Y^{(k)}$, where morphisms $f_k: X^{(k)} \rightarrow \Affine$ and $g_k: Y^{(k)} \rightarrow \Affine$ are nonconstant. If all $Y^{(r)}$ for $r < k$ are generically $\LS(Y^{(r)}, g_r)$-flexible, then $X^{(k)}$ is generically $\LS(X^{(k)}, h)$-flexible.
\end{proposition}

Note that varieties $Y^{(k)}$ can also be constructed in the same manner starting from $\Affine^{m_k}$. Hence we obtain the family of generically $\LS(X, f)$-flexible varieties of the form
\[
X^{(k)} = (\dots((\Affine^{m_1} \times_{\Affine} \Affine^{m_2}) \times_{\Affine} (\dots)) \times_{\Affine} (\dots) \times_{\Affine} \dots ).
\]
The local slice $h$ relative to which such construction is $\LS(X^{(k)}, h)$-flexible is inherited from one of the $\Affine^{m_i}$ components. 

However, this family does not describe all generically $\LS$-flexible varieties. Indeed, consider the following one.
\[
\begin{cases}
    yu = x P(x), \\
    vx = u Q(u), \\
    yv = P(x) Q(u).
\end{cases}
\]
It is an example of Danilov-Gizatullin surface of type $[[0, 0, -a, -b]]$ (Danielewski variety also belongs to this class of surfaces and has a type $[[0, 0, -a]]$). Such varieties appear in the study of affine modifications and Gizatullin surfaces. We would like to note that this surface is generically $\LS(x)$-flexible, which can be checked by extending LNDs from $\{yu = x P(x)\}$ and $\{vx = u Q(u)\}$.

There appears a natural question regarding generic $\LS$-flexibility.

\begin{question}
    Considering fiber products and affine modifications of affine spaces, what is the most general class of varieties that have generic $\LS$-flexibility? Which of them are $\LS$-flexible?
\end{question}

\begin{problem}
    Are there any exotic examples of generic $\LS$-flexibility?
\end{problem}

In the general case of $Z$, when we consider the group $\SAut(X, f)_{eq}$ instead of $\LS(X, f)$, there is a trivial example of projection $\pi_Z: Z \times W \rightarrow Z$. When $Z$ and $W$ are generically flexible, $Z \times W$ is generically $\SAut(Z \times W, \pi_Z)_{eq}$-flexible, and the fiber product is $(Z \times W) \times_Z Y \cong W \times Y$.

\subsection{Flexibility}\label{ssec_fiber_product_affine_flexibility}


Due to proposition \ref{proposition_fiber_affine_gen_flex} we shall consider two distinct cases in our study of flexibility
\begin{enumerate}
    \item $f$ is a local slice, $X$ is $\LS(X, f)$-flexible and $Y$ is flexible.
    \item $f$ and $g$ are local slices, $X$ and $Y$ are flexible.
\end{enumerate}
For both there is an open $\SAut(\FiberK)_{ext}$-orbit $\mathcal{O}$ on $\FiberK$ which may or may not coincide with the regular locus of the fiber product.

To use our general results of the section \ref{sec_fiber_product} and prove flexibility we need to establish that regular locus of $\FiberK$ is mapped to regular locus of $X$ under projection. Here we follow the path of \cite{Arzhantsev-suspensions}.

\begin{lemma}\label{lemma_reg}
Let $\pi: \FiberK \rightarrow X$ denote the restriction of the projection $X \times Y \rightarrow X$ to the fiber product. Then $\pi((\FiberK)_{\reg}) \subseteq X_{\reg}$.
\end{lemma}

\begin{proof}
Let $J_X$ be the Jacobian matrix of $X$ while $J_Y$ be the Jacobian matrix of $Y$. The Jacobian matrix of the fiber product is as follows
\[
J = \begin{pmatrix}
J_X & 0 \\
0 & J_Y \\
\nabla f & - \nabla g
\end{pmatrix}
\]
Let $n$ and $m$ be sizes of corresponding affine spaces in which $X$ and $Y$ are embedded. A point $P \in \FiberK$ is regular only if the rank of $J$ attains its maximal value $n + m - \dim (\FiberK)$ at this point. The same is true for $\rk \, J_X$ and $n - \dim X$, and $\rk \, J_Y$ and $m - \dim Y$. Recalling that regular functions $f$ and $g$ are nonconstant, the dimension of $\FiberK$ must be $\dim X + \dim Y - 1$. Since $\rk \, J \leq \rk \, J_X + \rk \, J_Y + 1$, we have $\pi(Y_{\reg}) \subseteq X_{\reg}$.
\end{proof}

\begin{definition}
    Let us define the following subvarieties of $X$
    \[
    \mathcal{D}_f = \VV(D_X f \, | \, D_X \in \LND(X)),
    \]
    \[
    \mathcal{L}_f = \VV(D_X f \, | \, D_X \in \LND(X), \, \deg_{D_X} f = 1) \subseteq \mathcal{D}_f.
    \]
\end{definition}

Sufficient conditions on flexibility will be formulated with the use of these subvarieties. Let us notice the following property.

\begin{lemma}
    Let $X$ be flexible. Then $\mathcal{D}_f \cap X_{\reg} = \VV(\nabla f) \cap X_{\reg}$.
\end{lemma}

\begin{proof}
    Indeed, the inclusion of the right part in the left is obvious. Let regular point $x$ lie in $\mathcal{D}_f$. Since $X$ is flexible then the tangent space at each regular point is generated by all LNDs. Therefore, if $\nabla f(x) \neq 0$ it would mean that there exist LND $D$ such that $(D f)(x) \neq 0$. We obtained the contradiction.
\end{proof}

Unfortunately, a similar equality $\mathcal{L}_f \cap X_{\reg} = \VV(\nabla f) \cap X_{\reg}$ might not hold for $\LS(X, f)$-flexible $X$. Even if $X$ is $\LS(X, f)$-flexible it does not mean that the family of $\Ga$-actions that correspond to LND $D: D^2 f = 0$ is closed under conjugations by $g \in \LS(X, f)$. Therefore, a tangent space at a regular point might not be generated by tangent spaces to $\Ga$-orbits of such family. It means that the same argument that was used in the lemma won't work and we can only guarantee $\mathcal{L}_f \cap X_{\reg} \supseteq \VV(\nabla f) \cap X_{\reg}$.

\begin{theorem}\label{theorem_ls_flexibility}
    Let $X$ be $\LS(X, f)$-flexible and $Y$ be flexible. If $\mathcal{L}_f \times_{\Affine} \mathcal{D}_g$ lies in the singular locus of $\FiberK$ then $\FiberK$ is flexible. In particular, it suffice to assume $\mathcal{L}_f \subseteq X_{\sing}$ or $\mathcal{D}_g \subseteq Y_{\sing}$.
\end{theorem}

\begin{proof}
    Lemma \ref{lemma_saut_dz_orbit} applied to $Z = \Affine$ allows us to distinguish an open set $U = U_x \times_{\Affine} U_y$ lying in a $\SAut(\FiberK)_{ext}$-orbit. The complement to $U$ can be broken into three distinct subsets: $(X \setminus U_x) \times_{\Affine} U_y$ and $U_x \times_{\Affine} (Y \setminus U_y)$ and $(X \setminus U_x) \times_{\Affine} (Y \setminus U_y)$.

    Let us remind of LND extensions that we have:
    \begin{enumerate}
        \item $D = D_X$ if $D_X f = 0$.
        \item $D = D_Y$ if $D_Y g = 0$.
        \item $D = (D_Y g) D_X + (D_X f) D_Y$ if $D_X f \neq 0, D_X^2 f = 0$ and $D_Y$ is arbitrary.
    \end{enumerate}
    For a given point $P \in \FiberK$ if $(D_X f)(P_x) \neq 0$ then $\SAut(Y, P) = \SAut(Y)$. Indeed, any $D_Y$ can be paired to $D_X$ to form an extended LND, and $(D_X f)(P_x) \neq 0$ provides a condition from the definition of $\SAut(Y, P)$. In a similar way, the equality $\SAut(X, P) = \SAut(X)$ follows from $(D_Y g)(P_y) \neq 0$.

    For a regular point $P \in \FiberK$ if all $(D_X f)(P_x)$ and $(D_Y g)(P_y)$ vanish then its $\SAut(\FiberK)_{ext}$-orbit is just $P$. In the virtue of this, hereby we suppose that $P$ is regular and either $(D_X f)(P_x) \neq 0$ or $(D_Y g)(P_y) \neq 0$ holds. From regularity it follows $P_x \in X_{\reg}$ and $P_y \in Y_{\reg}$. Recalling that both varieties are flexible, for such $P$ we have that either $\SAut(X, P) \ldotp P_x$ is open in $X$ or $\SAut(Y, P) \ldotp P_y$ is open in $Y$.
    
    Lemma \ref{lemma_saut_x_p_subvariety} applied to such LNDs and $P \in (X \setminus U_x) \times_{\Affine} Y$ gives the following.

    1. If $P \in (X \setminus U_x) \times_{\Affine} (Y \setminus U_y)$ then we can find an automorphism of $\SAut(\FiberK)_{ext}$ that maps $P$ out of this subvariety.
    
    2. Let $P \in (X \setminus U_x) \times_{\Affine} U_y$. If all $(D_Y g)(P_y) = 0$, it means that $P$ lies in the subvariety $(X \setminus U_x) \times_{\Affine} \mathcal{D}_g$ and the procedure the same as before.
    
    3. If $P \in (X \setminus U_x) \times_{\Affine} U_y$ and $P_y \notin \mathcal{D}_g$ then the $X$-projection of the orbit of $P$ is dense. Thus $P$ can be mapped out of the given subvariety while preserving the condition $P_y \in U_y$. The image under such mapping can only lie in the open $U_x \times U_y$.
    
    With $P \in U_x \times_{\Affine} (Y \setminus U_y)$ the algorithm is the same. Therefore we can map $P$ in the open orbit on the fiber product. By assuming that there is no regular points on $\mathcal{L}_f \times_{\Affine} \mathcal{D}_g$ we obtain the flexibility.
\end{proof}

\begin{remark}
    If $\mathcal{L}_f \cap X_{\reg} \subseteq \VV(\nabla f) \cap X_{\reg}$ then it is enough for flexibility of the fiber product. Indeed, assume the opposite. Let $P \in \mathcal{L}_f \times_{\Affine} \mathcal{D}_g$ be a regular point of $\FiberK$. Then its projections $P_x$ and $P_y$ are regular. It implies $\nabla f = \nabla g = 0$ which contradicts with the condition that Jacobian matrix $J$ attrains it maximal value $\rk \, J_x + \rk \, J_y + 1$.
\end{remark}

\begin{theorem}\label{theorem_flexibility}
    Let $X$ and $Y$ be flexible varieties with local slice $f$ and $g$. If $\mathcal{L}_f \times_{\Affine} \mathcal{L}_g$ lies in the singular locus of $\FiberK$ then $\FiberK$ is flexible. In particular, it suffice to assume $\mathcal{L}_f \subseteq X_{\sing}$ or $\mathcal{L}_g \subseteq Y_{\sing}$.
\end{theorem}

\begin{proof}
    Recall that for flexible $X$ and $Y$ with local slices $f$ and $g$ nontrivial LNDs are
    \begin{enumerate}
        \item $D = (D_Y g) D_X + (D_X f) D_Y$ if $D_X f \neq 0, D_X^2 f = 0$ and $D_Y$ is arbitrary.
        \item $D = (D_Y g) D_X + (D_X f) D_Y$ if $D_Y f \neq 0, D_Y^2 f = 0$ and $D_X$ is arbitrary.
        \item $D = (D_Y g) D_X + (D_X f) D_Y$ if $D_X f \neq 0, D_X^2 f = 0$ and $D_Y f \neq 0, D_Y^2 f = 0$.
    \end{enumerate}
    After this the proof follows the same path as the proof of the previous theorem.
\end{proof}

\begin{remark}
    The condition $\mathcal{L}_f \times_{\Affine} \mathcal{L}_g \subseteq (\FiberK)_{\sing}$ can be stregthen to
    \[
    (\mathcal{D}_{f, inv} \times_{\Affine} \mathcal{L}_g) \cap (\mathcal{L}_f \times_{\Affine} \mathcal{D}_{g, inv}) \cap (\mathcal{L}_{f, inv} \times_{\Affine} \mathcal{L}_{g, inv}) \subseteq (\FiberK)_{\sing},
    \]
    where $W_{inv} \subseteq X$ corresponds to maximal $\LS(X, f)$-invariant subvariety of $W$.
\end{remark}

\begin{proof}
    We consider a regular point $P$ from $\mathcal{L}_f \times_{\Affine} \mathcal{L}_g$. If it does not lie in this subvariety, then by means of the theorem we can map it in the open orbit. We distinguish four cases depending on whether there is $D_X$ that does not admit the local slice $f$ and $(D_X f)(P_x) \neq 0$ and the same for $D_Y$ and $g$.

    \begin{enumerate}
        \item $P \in \mathcal{D}_f \times_{\Affine} \mathcal{D}_g$ corresponds to the case when all $(D_X f)(P_x)$ and $(D_Y g)(P_y)$ vanish. Here $\SAut(\FiberK)_{ext}$-orbit of $P$ is the point itself. However, $(\mathcal{D}_f \times_{\Affine} \mathcal{D}_g)$ cannot include regular point of $\FiberK$, therefore we omit this case.
        \item $P \in \mathcal{D}_{f, inv} \times_{\Affine} \mathcal{L}_g$ corresponds to the case when all $(D_X f)(P_x) = 0$ and there is $D_Y$ such that it does not admit local slice $g$ and $(D_Y g)(P_y) \neq 0$. If $P \notin \mathcal{D}_{f, inv} \times_{\Affine} \mathcal{L}_g$ then by means of the lemma \ref{lemma_saut_x_p_subvariety} we can move the point from this subvariety.
        \item $P \in \mathcal{L}_f \times_{\Affine} \mathcal{D}_{g, inv}$ is symmetrical to the previous one.
        \item $P \in \mathcal{L}_{f, inv} \times_{\Affine} \mathcal{L}_{g, inv}$ corresponds to the general case when there is $D_X$ that does not admit the local slice $f$ and $(D_X f)(P_x) \neq 0$ and the same for $D_Y$ and $g$. Here again the lemma \ref{lemma_saut_x_p_subvariety} is used.
    \end{enumerate}
\end{proof}

If $f$ is a slice then $\mathcal{L}_f = \emptyset$ holds apriori. This case gives fruitful results and will be investigated in the next subsection. In other cases there exist a construction of morphisms $f$ and $g$ that guarantees that condition $\mathcal{L}_f \times_{\Affine} \mathcal{L}_g \subseteq (\FiberK)_{\sing}$ of the theorem \ref{theorem_flexibility} hold.

\begin{lemma}\label{lemma_ls_contruction}
    Fix a nonzero LND $D_X$ on $X$. Let $r$ be a local slice of $D_X$ and $\alpha \in \Ker D_X$. Let $p$ be such that $p^n = \beta D_X r$ for some positive $n$ and $\beta \in \Ker D_X$. Construct new local slice of $D_X$ as $f = \alpha p r + c$ for some $c \in \KK \setminus \{0\}$. Then for $x \in \mathcal{L}_f$ the funcion attends only constant values $f(x) = c$.
\end{lemma}

\begin{proof}
    $p \in \Ker D_X$ since the kernel of an LND is factorially closed and $\beta (D_X r) \in \Ker D_X$. Let us compute the radical of the ideal and make sure it contains $\alpha p$:
    \[
    \sqrt{I(\mathcal{L}_f)} \supseteq \sqrt{(D_X f)} = \sqrt{(\alpha p D_X r)} \ni \alpha p.
    \]
    For the points $x \in \mathcal{L}_f$ it means $f(x) = c$.
\end{proof}

\begin{proposition}
    Let $X$ and $Y$ be flexible. Let $f$ and $g$ be their local slices constructed by the means of the lemma \ref{lemma_ls_contruction} with different constants $c_f$ and $c_g$. Then the fiber product $X \times_{\Affine} Y$ defined by $f$ and $g$ is flexible.
\end{proposition}

\begin{proof}
    For $P \in \mathcal{L}_f \times_{\Affine} \mathcal{L}_g$ we have $c_f = f(P_x) = g(P_y) = c_g$. Contradiction gives us $\mathcal{L}_f \times_{\Affine} \mathcal{L}_g = \emptyset$, and hence theorem \ref{theorem_flexibility} can be applied.
\end{proof}

This proposition provides simple and constructive way to produce new examples of flexible varieties. Moreover, since the construction of lemma \ref{lemma_ls_contruction} requires only choosing a nontrivial LND of a variety we obtain the following.

\begin{corollary}
    For flexible varieties $X$ and $Y$ there exist $f: X \rightarrow \Affine$ and $g: Y \rightarrow \Affine$ such that corresponding fiber product $\FiberK$ is also flexible.
\end{corollary}

Finally, regarding \cite[Problem 5.3]{Gaifullin-divisor} we yield a new class of varieties that are flexible in codimension one, i.e. such varieties do not admit a $\SAut$-invariant divisor. Indeed, under conditions of theorem \ref{theorem_ls_flexibility} we have $\codim (\mathcal{L}_f \times_{\Affine} \mathcal{D}_g) \geq 2$ and under conditions of theorem \ref{theorem_flexibility} we have $\codim (\mathcal{L}_f \times_{\Affine} \mathcal{L}_g) \geq 2$.

\subsection{Cylinders over varieties and stable flexibility index}\label{ssec_fiber_product_affine_cylinders}

Throughtout this subsection we as always suppose that all varieties are irreducible.

Variety $X$ is called \textit{stably flexible} if there exist nonnegative $m$ such that $X \times \Affine^m$ is flexible. If $X$ is flexible then it is obviously stably flexible. One may obtain a nontrivial example of stable flexibility by considering Danielewski variety. It was used as counterexample to Zariski Cancellation Problem.
\[
\{xy^2 = z^2 - 1\} \times \Affine \cong \{xy = z^2 - 1\} \times \Affine.
\]
It is known that $\{xy^2 = z^2 - 1\}$ is semi-rigid while $\{xy = z^2 - 1\}$ is flexible. Thus, $\{xy^2 = z^2 - 1\}$ is stably flexible. More general assumption is that flexibility of $X \times \Affine^m$ implies flexibility of $X \times \Affine$, but the status of this hypothesis is still unresolved by the date of this paper.

We define the following invariant of a variety based on a notion of stable flexibility.

\begin{definition}
    \textit{Stable flexibility index} $\sflex (X)$ is a minimal nonnegative $m$ such that $X \times \Affine^m$ is flexible.
\end{definition}

For a flexible $X$ this index is zero. If there does not exist proper $m$ for a variety, then index is consider to be infinite. For Danielewski variety $W = \{xy^2 = z^2 - 1\}$ above we yield $\sflex (W) = 1$.





\begin{proposition}\label{proposition_w_y_flex}
    If $W \times \Affine$ is flexible and $Y$ is flexible then $W \times Y$ is also flexible.
\end{proposition}

\begin{proof}
    Let $g$ be some local slice of $Y$ and $f$ be a coordinate on the affine line $\Affine$ of $W \times \Affine$. Then the fiber product of $W \times \Affine$ and $Y$ defined by $f$ and $g$ gives
    \[
    (W \times \Affine) \times_{\Affine} Y \cong W \times Y.
    \]
    For a slice $f$ condition $\mathcal{L}_f = \emptyset$ holds apriori. Therefore, the fiber product is flexible by theorem \ref{theorem_flexibility}.
\end{proof}

\begin{proposition}
    For the product of varieties
    \[
    \sflex (X_1 \times \dots \times X_n) \leq \max \left(0, \sum_{i = 1}^n \sflex(X_i) - n + 1\right).
    \]
    In particular, if all $\sflex(X_i) = 1$ then $\sflex (X_1 \times \dots \times X_n) = 1$.
\end{proposition}

\begin{proof}
    We will prove it by induction. If $X_1 \times \Affine^{m_1}$ is flexible then so is $(X_1 \times \Affine^{m_1 - 1}) \times (X_2 \times \Affine^{m_2}) = X_1 \times X_2 \times \Affine^{m_1 + m_2 - 1}$. The induction step is proved in the same way.
\end{proof}

Thus, for instance, from flexibility of the cylinder $X \times \Affine$ it follows that the cylinder $X^n \times \Affine$ is also flexible. Another example is that flexibility of $X \times \Affine$ and $Y \times \Affine$ implies flexibility of $X \times Y \times \Affine$.

\section{$m$-suspensions}\label{sec_suspensions}

\begin{definition}
Fix a positive integer $m$. Let $f \in \KK[X] \setminus \KK$, and let $k_1, \dots, k_m$ be positive integers. Define the affine algebraic variety
\[
Y = \Susp(X, f, k_1, \dots, k_m) = \mathbb{V}(y_1^{k_1} y_2^{k_2} \dots y_m^{k_m} - f(x)) \subset X \times \Affine^m,
\]
called the \emph{$m$-suspension} over $X$ with weights $k_1, \dots, k_m$.
\end{definition}

Such a variety $Y$ may be reducible; for example, consider $\Susp(X, x^2, 2, \dots, 2)$. In certain special cases, the question of irreducibility has been resolved. In particular, $m$-suspensions over the affine line ($X \cong \Affine$) have the irreducibility criterion established in \cite{Danielewski}, while $m$-suspensions of the form $\Susp(X, f, 1, \dots, 1)$ over an irreducible variety $X$ are themselves irreducible, as follows from \cite[Lemma 3.1]{Arzhantsev-suspensions}. In the general case, however, it is difficult to guarantee irreducibility by imposing only assumptions on $f(x)$. For this reason, throughout the remainder of the paper we assume that $Y$ is irreducible.

Let us notice that $m$-suspension is actually the fiber product
\[
\Susp(X, f, k_1, \dots, k_m) = X \times_{\Affine} \Affine^m
\]
defined by morphism $f(x)$ and $g(y) = y_1^{k_1} y_2^{k_2} \dots y_m^{k_m}$. When $k_i = 1$ for some $k_i$, morphism $g$ becomes a local slice of $\Affine^m$. If all weights equal one, then $\Affine^m$ is $\LS(\Affine^m, g)$-flexible.

\subsection{Field Makar-Limanov invariant and flexibility}\label{ssec_suspensions_FML_flexibility}


We start, as usual, by applying more general results to the partial case of $m$-suspension.

\begin{proposition}
Let $Y = \Susp(X, f, k_1, \dots, k_m)$.

\begin{enumerate}
\item If $\forall \, i: k_i = 1$ then $\FML(Y) \subseteq \FML(X)$.
\item If $\exists \, i, j: k_i = 1, \, k_j > 1$ and $f$ is a local slice of $X$, then $\FML(Y) \subseteq \FML(X)$.
\item If $\forall \, i: k_i > 1$ and $f$ is a local slice of $X$, then $\FML(Y) \subseteq \KK(X)^{\LS(X, f)}$.
\end{enumerate}

\end{proposition}

\begin{proof}
    It follows from proposition \ref{proposition_fiber_affine_FML}.

    1. $g$ is a local slice and $\Affine^m$ is $\LS(\Affine^m, g)$-flexible.

    2. $f$ and $g$ are local slices.

    3. $f$ is a local slice.
\end{proof}

From this a corresponding statement on generic flexibility follows. It easily deduced and therefore we omit writing it.

Let $J_X$ denote the Jacobian matrix of the variety $X \subseteq \Affine^n$, and let $J_W$ denote the Jacobian matrix of a subvariety $W \subseteq X$ obtained from $J_X$ by adjoining the rows corresponding to the defining equations of $W$. Define $\RegY$ as the set that consists precisely of points of $W$ for which $\rk J_W = n - \dim W$. Since $r = n - \dim X$ is the maximal rank of $J_X$, this condition can also be written as $\rk J_W = r + \codim_X W$. Let us also notice that $\RegY$ and $W_{reg}$ do not coincide in general case. One can think of $\RegY$ as of regular points of $W$ with respect to the fact that $W$ is a subvariety of $X$.

Regarding the latter notion, our main object of interest will be the set $\RegVf$ for the divisor $\VV(f) \subseteq X$. Let us only notice that $\RegVf \subseteq \VV(f) \cap X_{\reg}$. We also introduce the set
\[
\Rf = \mathcal{L}_f \cap \RegVf.
\]
Since for points of $\RegVf$ it is necessary $\{\nabla f \neq 0\}$, we can simply write
\[
\Rf \subseteq \mathcal{L}_f \cap \VV(f) \cap \{\nabla f \neq 0\}.
\]

Below we present theorem on flexibility of $m$-suspensions with different weights. The flexibility in case of weights $\forall \, i : k_i = 1$ was already established in \cite[Theorem 3.2]{Arzhantsev-suspensions} but for the completeness we include it as well.

\begin{theorem}\label{theorem_suspension_flexibility}
    In the following cases $Y = \Susp(X, f, k_1, \dots, k_m)$ is flexible.

    \begin{enumerate}
        \item $\forall \, i: k_i = 1$ and $X$ is flexible.
        \item $\exists \, i, j: k_i = 1, \, k_j > 1$, $f$ is a local slice, $X$ is flexible and $\Rf = \emptyset$.
        \item $\forall \, i: k_i > 1$, $f$ is a local slice, $X$ is $\LS(X, f)$-flexible and $\Rf = \emptyset$.
    \end{enumerate}
\end{theorem}

\begin{proof}
    We begin with the observation that $\mathcal{L}_g \subseteq \VV(g, \nabla g)$. Indeed, by $\mathcal{L}_g$ definition $\frac{\partial}{\partial y_1} y_1^{k_1} \dots y_m^{k_m} = k_1 y_1^{k_1 - 1} \dots y_m^{k_m}$ vanish and so is $g(y)$. These LNDs $\frac{\partial}{\partial y_i}$ will appear in both notions of $\mathcal{L}_g$ and $\mathcal{D}_g$. Thus, for all three cases regardless of subvarieties we will consider ($\mathcal{D}_f \times_{\Affine} \mathcal{L}_g$ or $\mathcal{L}_f \times_{\Affine} \mathcal{L}_g$) their points will satisfy $f(P_x) = g(P_y) = 0$ and $\nabla g (P_y) = 0$.

    1. $\Affine^m$ is $\LS(\Affine^m, g)$-flexible for $g(y) = y_1 \dots y_m$ and $\mathcal{L}_g \subseteq \VV(\nabla g)$. By the remark to the theorem \ref{theorem_ls_flexibility} it is enough for flexibility.
    
    2. $g$ is a local slice for $\frac{\partial}{\partial y_i}$ and $f$ is a local slice by definition. Thus we have to prove $\mathcal{L}_f \times_{\Affine} \mathcal{L}_g \subseteq Y_{\sing}$ for the flexibility of $Y$. Let $P$ be a regular point of $Y$ such that $P \in \mathcal{L}_f \times_{\Affine} \mathcal{L}_g$. The rank of Jacobian matrix
    \[
    J = \begin{pmatrix}
    J_X & 0 \\
    \nabla f & - \nabla g
    \end{pmatrix}
    \]
    attains its maximal value $\rk J_X + 1$ in spite of $\nabla g (P_y) = 0$ and $f(P_x) = 0$. Therefore, $P_x \in \mathcal{L}_f \cap \RegVf = \Rf$ which is empty.

    3. Proof of $\mathcal{L}_f \times_{\Affine} \mathcal{D}_g \subseteq Y_{\sing}$ is similar to the reasoning above.
\end{proof}

We can apply construction of a local slice that guarantees flexibility in our case. This is well illustrated by the following example. 

\begin{example}
    Let $X$ be defined by
    \[
    X = \VV(xy - z^n - f_{n - 1}(y) z^{n - 1} - \dots - f_1(y) z - f_0(y)) \subset \Affine^3
    \]
    for arbitrary polynomials $f_0(y), \dots, f_{n - 1}(y) \in \KK[y]$ and $n \ge 1$. It is well known that such $X$ is a flexible Danielewski surface. Consider the $(m + l)$-suspension
    \[
    Y = \VV(X, u_1 \dots u_m v_1^{k_1} \dots v_l^{k_l} - zyf(y) - c).
    \]
    Then it is flexible for any $f(y) \in \KK[y]$, $c \in \KK \setminus \{0\}$, $m, l \ge 1$, and $k_j > 1$.
\end{example}

\begin{proof}
    Consider LND
    \[
    \delta (x) = \frac{\partial}{\partial z} \left(z^n + \sum_{i = 0}^{n - 1} f_i(y) z^i\right), \;\; \delta (z) = y, \;\; \delta (y) = 0
    \]
    and its local slice $zyf(y) - c$.
\end{proof}


\subsection{Bisuspensions}\label{ssec_suspensions_bisuspensions}


Before moving on we would like to shortly consider a subclass of $m$-suspensions that will be useful in case of trinomial varieties. It was introduced in \cite{Non-cancellative} by the name of \textit{bisuspension}.

\begin{definition}
    Let $f$ be a nonzero regular function on an affine variety $X$. We fix positive integers $m, n$ and $k_1, \dots, k_m, s_1, \dots, s_n$. By $m, n$-bisuspension we mean a subvariety in $\KK^{m + n} \times X$ cut by
    \[
    y_1^{k_1} \dots y_m^{k_m} - z_1^{s_1} \dots z_n^{s_n} = f,
    \]
    where are $y_1, \dots, y_m, z_1, \dots, z_n$ are coordinate function on $\KK^{m + n}$. We denote this variety by $\Bisusp_{m, n} (X, f, k_1, \dots, k_m, s_1, \dots, s_n)$.
\end{definition}

Bisuspension is a particular case of suspension with a function $f + z_1^{s_1} \dots z_n^{s_n}$. However, the main interest is in bisuspension with even weights:
\[
\Bisusp_{m, n} (X, f, 2, 2p_2, \dots, 2p_m, 2, 2q_2, \dots, 2q_n).
\]
They allow LNDs of the form
\[
\delta_{+} = z_2^{q_2} \dots z_n^{q_n} \frac{\partial}{\partial y_1} + y_2^{p_2} \dots y_m^{p_m} \frac{\partial}{\partial z_1}.
\]
\[
\delta_{-} = z_2^{q_2} \dots z_n^{q_n} \frac{\partial}{\partial y_1} - y_2^{p_2} \dots y_m^{p_m} \frac{\partial}{\partial z_1}.
\]

The reason for interest to bisuspensions in our case is well explained by the following statement.

\begin{lemma}\label{bisuspension_local_slice}
    Consider $g(y, z) = y_1^{2} y_2^{2p_2} \dots y_m^{2p_m} - z_1^{2} z_2^{2q_2} \dots z_n^{2q_n}$. Then it is a local slice for both $\delta_{+}$ and $\delta_{-}$. Moreover, if all $p_2 = \dots = p_m = 2$ and $q_2 = \dots = q_n = 2$ then corresponding affine space $\Affine^{m + n}$ is generically $\LS(\Affine^{m + n}, g)$-flexible.
\end{lemma}

\begin{proof}
    Let us check at first that $g$ is a local slice of $\delta_{+}$.
    \[
    \delta_{+} g = 2 y_2^{p_2} \dots y_m^{p_m} z_2^{q_2} \dots z_n^{q_n} (y_1 z_2^{q_2} \dots z_n^{q_n} - z_1 y_2^{p_2} \dots y_m^{p_m}).
    \]
    And therefore $\delta_{+}^2 g = 0$. For $\delta_{-}$ everything remains similar.

    When all weights equal $2$ regular function $g$ is the local slice for all LNDs as
    \[
    \delta_{i, j, +} = \frac{z_1 \dots z_m}{z_j} \frac{\partial}{\partial y_i} + \frac{y_1 \dots y_n}{y_i} \frac{\partial}{\partial z_j}.
    \]
    \[
    \delta_{i, j, -} = \frac{z_1 \dots z_m}{z_j} \frac{\partial}{\partial y_i} - \frac{y_1 \dots y_n}{y_i} \frac{\partial}{\partial z_j}.
    \]
    On the open set of $\Affine^{m + n}$ where all coordinate functions are nonzero such LNDs generate the whole tangent space.
\end{proof}

\begin{remark}
    Let us notice that this example of generic $\LS$-flexibility is a partial case of what we considered earlier. Indeed, $\Affine^{m + n}$ is mere a sequence of suspensions starting with $\Affine^2$:
    \[
    \begin{cases}
        y_1 \dots y_m = y, \\
        z_1 \dots z_n = z.
    \end{cases}
    \]
    Since $y^2 - z^2 = (y - z)(y + z)$ affine space $\Affine^2$ is $\LS(\Affine^2, y^2 - z^2)$-flexible. By proposition \ref{proposition_fiber_affine_gen_flex} we have that $\Affine^{m + n}$ is generically $\LS(\Affine^{m + n}, y^2 - z^2)$-flexible or, which is the same, generically $\LS(\Affine^{m + n}, y_1^2 \dots y_m^2 - z_1^2 \dots z_n^2)$-flexible.
\end{remark}

\begin{proposition}\label{proposition_bisuspension_fml}
Let $Y = \Bisusp_{m, n} (X, f, 2, 2p_2, \dots, 2p_m, 2, 2q_2, \dots, 2q_n)$. If either $\forall \, i, j: p_i = q_j = 1$ or $f$ is a local slice of $X$ then $\FML(Y) \subseteq \FML(X)$.
\end{proposition}

\begin{proof}
    The statement follows from lemma \ref{bisuspension_local_slice} and theorem \ref{proposition_fiber_affine_FML}.
\end{proof}

\subsection{Trinomial varieties}\label{ssec_suspensions_trinomials}

Fix an integer $k \geq 2$, a non-negative integer $n_0$, and, for each $i \in \{1, \dots, k\}$, a positive integer $n_i$. We will consider the ring of polynomials in the variables $T_{ij}, 0 \leq i \leq k, 1 \leq j \leq n_i$. For each $i \in \{0, \dots, k\}$, fix a tuple $l_i = (l_{i1}, \dots, l_{in_i})$ of positive integers and define the monomial
\[
T_i^{l_i} = T_{i1}^{l_{i1}} \dots T_{in_i}^{l_{in_i}}.
\]
Here, if $n_0 = 0$ (and, consequently, $l_0$ is the empty tuple) then we set $T_0^{l_0} = 1$.

Fix distinct $\lambda_2, \dots, \lambda_k \in \KK \setminus \{0\}$. By definition, a \textit{trinomial variety} is defined by system of equations of the form
\[
\begin{cases}
\lambda_2 T_0^{l_0} + T_1^{l_1} - T_2^{l_2} = 0, \\
\lambda_3 T_0^{l_0} + T_1^{l_1} - T_3^{l_3} = 0 \\
\dots, \\
\lambda_k T_0^{l_0} + T_1^{l_1} - T_k^{l_k} = 0.
\end{cases}
\]
In particular, a \textit{trinomial hypersurface} is a trinomial variety that is defined by a single equation of the form above.

In \cite{Gaifullin-suspensions} Gaifullin introduced five types of trinomial hypersurfaces and proved that they are flexible.

\begin{center}
\renewcommand{\arraystretch}{1.5}
\begin{tabular}{|c|l|}
\hline
\(H_1\) & \(\mathbb{V}(T_0^{l_0} + T_1^{l_1} + T_2^{1})\) \\
\hline
\(H_2\) & \(\mathbb{V}(T_0^{2} + T_1^{2} + T_2^{l_2})\) \\
\hline
\(H_3\) & \(\mathbb{V}(T_{01} \widehat{T}_0^{l_0} + T_1^{l_1} + T_{21} \widehat{T}_2^{l_2})\) \\
\hline
\(H_4\) & \(\mathbb{V}(T_{01}^2 \widehat{T}_0^{2m_0} + T_{11}^2 \widehat{T}_1^{2m_1} + T_{21} \widehat{T}_2^{l_2})\) \\
\hline
\(H_5\) & \(\mathbb{V}(T_{01}^2 \widehat{T}_0^{2m_0} + T_{11}^2 \widehat{T}_1^{2m_1} + T_{21}^2 \widehat{T}_2^{2m_2})\) \\
\hline
\end{tabular}
\end{center}

Here we denote
\begin{align*}
T_i^1 &= T_{i1} T_{i2} \dots T_{in_i}, \quad T_i^2 = T_{i1}^2 T_{i2}^2 \dots T_{in_i}^2, \\
\widehat{T}_i^{2m_i} &= T_{i2}^{2m_{i2}} T_{i3}^{2m_{i3}} \dots T_{in_i}^{2m_{in_i}}, \quad \widehat{T}_i^{l_i} = T_{i2}^{l_{i2}} T_{i3}^{l_{i3}} \dots T_{in_i}^{l_{in_i}}.
\end{align*}

Let us begin with the observation that all types are fiber products of the form $\Affine^{n_0 + n_1} \times_{\Affine} \Affine^{n_2}$. In the following proposition we check how theorem \ref{theorem_suspension_flexibility} applied to $\Affine^{n_0 + n_1} \times_{\Affine} \Affine^{n_2}$ helps to deduce some of these results.

\begin{proposition}\label{proposition_h_flexible}
    Trinomial hypersurfaces of types $H_1, H_3, H_4$ are flexible and of type $H_2$ are generically flexible.
\end{proposition}

\begin{proof}
    $H_1$ is flexible as $n_2$-suspension with weights $(1, \dots, 1)$. $H_2$ is generically flexible since $\Affine^{n_0 + n_1}$ is generically $\LS(\Affine^{n_0 + n_1}, T_0^{2} + T_1^{2})$-flexible. Let us thoroughly investigate types $H_3$ and $H_4$.

    $H_4$ is $n_2$-suspension $\Susp(\Affine^{n_0 + n_1}, f, l_2)$ with weights $l_2 = (1, \hat{l}_2)$ and $f = T_{01}^2 \widehat{T}_0^{2m_0} + T_{11}^2 \widehat{T}_1^{2m_1}$ being a local slice for LNDs
    \[
    \delta_{+, -} = \widehat{T}_1^{m_1} \frac{\partial}{\partial T_{01}} \pm i \widehat{T}_0^{m_0} \frac{\partial}{\partial T_{11}}
    \]
    on $\Affine^{n_0 + n_1}$. Thus for the flexibility we have to ensure that $\mathcal{R}_f = \emptyset$ or, which is simpler, $\mathcal{L}_f \cap \VV(f) \subseteq \VV(\nabla f)$. Calculation gives us the following
    \[
    \mathcal{L}_f \cap \VV(f) \subseteq \VV(f, \delta_{+} f, \delta_{-} f) = \VV(f, \delta_{+} f + \delta_{-} f, \delta_{+} f - \delta_{-} f) =
    \]
    \[
    = \VV(T_{01}^2 \widehat{T}_0^{2m_0} + T_{11}^2 \widehat{T}_1^{2m_1}, T_{01} \widehat{T}_0^{2m_0} \widehat{T}_1^{m_1}, T_{11} \widehat{T}_0^{m_0} \widehat{T}_1^{2m_1}) \subseteq
    \]
    \[
    \subseteq \VV(T_{01}, T_{11}) \cup \VV(\widehat{T}_0^1, \widehat{T}_1^1) \subseteq \VV(\nabla f).
    \]
        
    For $H_3$ if a tuple $l_1$ contains $1$ then we denote by $\hat{l}_1$ the remaining tuple $l_1 = (1, \hat{l}_1)$. Let us notice that we can set a lot of restrictions on tuples $\hat{l}_0, \hat{l}_1, \hat{l}_2$ without limitations of generality. Firstly, a tuple $\hat{l}_0$ cannot contain $1$. In the opposite case we introduce a new variable $T_{01}^{'}$ equal to the product of all $T_{0r}$ with $l_{0r} = 1$. Then our initial variety is just a suspension over the new one $\{T_{0r_1} \dots T_{0r_s} = T_{01}^{'}\}$ and it suffice to prove that the new one is flexible. Of course, the same restrictions relate to $\hat{l}_1$ and $\hat{l}_2$. Secondly, we forbid for tuples $\hat{l}_0, \hat{l}_1, \hat{l}_2$ to be empty since it obviously implies that a variety is flexible as an affine space.
    
    Under aforementioned consideration for a suspension $\Susp(\Affine^{n_0 + n_1}, f)$ with $f = T_{01} \widehat{T}_0^{l_0} + T_1^{l_1}$ procedure similar to $H_4$ leads to the desired result.
    \[
    \mathcal{L}_f \cap \VV(f) \subseteq \VV(T_{01} \widehat{T}_0^{l_0} + T_1^{l_1}, \widehat{T}_0^{l_0}) = \VV(T_1^1, \widehat{T}_0^1) \subseteq \VV(\nabla f).
    \]
    Restrictions on tuples play here a crucial role since all partial derivations $\frac{\partial f}{\partial T_{0i}}, i > 0$ and $\frac{\partial f}{\partial T_{1i}}, i \geq 0$ are multiplies of $\widehat{T}_0^1$ or $T_1^1$ correspondingly. Without convenient conditions on tuples we would have to consider multiple derivations of $f$ in the definition of $\mathcal{L}_f$.
\end{proof}

\begin{remark}
    $H_5$ does not allow direct application of our methods. The only thing we can state here is that $H_5$ can be represented as $\Affine^{n_0 + n_1} \times_{\Affine^{n_1}} \Affine^{n_1 + n_2}$ with dominant morphisms
    \[
    f = (T_{01}^2 \widehat{T}_0^{2m_0} + \frac{1}{2} T_{11}^2 \widehat{T}_1^{2m_1}, T_{11}, \dots, T_{1 n_1}),
    \]
    \[
    g = (T_{21}^2 \widehat{T}_2^{2m_2} - \frac{1}{2} T_{31}^2 \widehat{T}_3^{2m_1}, T_{31}, \dots, T_{3 n_1}).
    \]
\end{remark}

The following types of trinomial varieties for an arbitrary \(k \ge 3\) were introduced in \cite{Flexibility_Trinomials}.

\vspace{1em}

\begin{center}
\renewcommand{\arraystretch}{1.5}
\begin{tabular}{|c|l|}
\hline
\(V_1\) & \(\mathbb{V}(\lambda_i T_0^{l_0} + T_1^{l_1} - T_i^{1}, 2 \le i \le k)\) \\
\hline
\(V_2\) & \(\mathbb{V}(\lambda_i T_0^{2} + T_1^{2} + T_i^{l_i}, 2 \le i \le k)\) \\
\hline
\(V_3\) & \(\mathbb{V}(\lambda_i T_{01} \widehat{T}_0^{l_0} + T_1^{l_1} - T_{i1} \widehat{T}_i^{l_i}, 2 \le i \le k)\) \\
\hline
\(V_4\) & \(\mathbb{V}(\lambda_i T_{01}^2 \widehat{T}_0^{2m_0} - T_{11}^2 \widehat{T}_1^{2m_1} - T_{i1} \widehat{T}_i^{l_i}, 2 \le i \le k)\) \\
\hline
\(V_5\) & \(\mathbb{V}(\lambda_i T_{01}^2 \widehat{T}_0^{2m_0} + T_{11}^2 \widehat{T}_1^{2m_1} + T_{i1}^2 \widehat{T}_i^{2m_i}, 2 \le i \le k)\) \\
\hline
\end{tabular}
\end{center}

\vspace{1em}

In the same paper, it was proved that varieties of types \(V_1\), \(V_3\) and \(V_4\) are flexible. We would like to show how our sufficient condition help to prove it in alternative way.

\begin{theorem}
Trinomial varieties of types \(V_1\), \(V_3\) and \(V_4\) are flexible.
\end{theorem}

\begin{proof}
    Varieties of types $V_1, V_3$ and $V_5$ are implemented as sequences $X^{(k)}$ of suspensions starting with flexible varieties of types $H_1, H_3$ and $H_5$ correspondingly. We will prove the statement by induction. The base case was already proved earlier therefore it is only left to prove the induction step. We assume the same restrictions on tuples as in the proof of proposition \ref{proposition_h_flexible}. Of course, $V_1$ is automatically flexible since all of its tuples $\hat{l}_i = (1, \dots, 1)$.

    For the type $V_3$ we have $X^{(k + 1)} = \Susp(X^{(k)}, f_k, l_k)$ with weights $l_k = (1, \hat{l}_k)$ and function $f_k = \lambda_k T_{01} \widehat{T}_0^{l_0} + T_1^{l_1}$ of flexible $X^{(k)}$. This function is a local slice of $X^{(k)}$ inherited through a sequence of suspensions from $X^{(1)} = \Affine^{n_0 + n_1}$. We also can point out an LND relative to which $f_k$ is a local slice
    \[
    \delta = \widehat{T}_2^{l_2} \dots \widehat{T}_k^{l_k} \frac{\partial}{\partial T_{01}} + \sum_{i = 2}^k \lambda_i \widehat{T}_0^{l_0} \widehat{T}_2^{l_2} \dots \widehat{T}_{i-1}^{l_{i - 1}} \widehat{T}_{i+1}^{l_{i + 1}} \dots \widehat{T}_k^{l_k} \frac{\partial}{\partial T_{i1}}.
    \]
    Thus we can apply our theorem of flexibility for suspensions. As always, it is only left to calculate $\mathcal{R}_{f_k} = \mathcal{L}_{f_k} \cap \operatorname{Reg}_{X^{(k)}} \VV(f_k)$.
    
    We recall that $\operatorname{Reg}_{X^{(k)}} \VV(f_k)$ represents the set of points of $\VV(f_k) \subseteq X^{(k)}$ for which the rank of the following Jacobian matrix attains value $(n_0 + \dots + n_k) - \dim X^{(k)}$ which is $k - 1$.
    \[
    J = \begin{pmatrix}
        \lambda_2 \widehat{T}_0^{l_0} & \lambda_2 T_{01} \nabla \widehat{T}_0^{l_0} & \nabla T_1^{l_1} & J_2 & 0 & \dots & 0 & 0\\
        \lambda_3 \widehat{T}_0^{l_0} & \lambda_3 T_{01} \nabla \widehat{T}_0^{l_0} & \nabla T_1^{l_1} & 0 & J_3 & \dots & 0 & 0\\
        \dots & \dots & \dots & \dots & \dots & \dots & \dots & \dots \\
        \lambda_{k - 1} \widehat{T}_0^{l_0} & \lambda_{k - 1} T_{01} \nabla \widehat{T}_0^{l_0} & \nabla T_1^{l_1} & 0 & 0 & \dots & J_{k - 1} & 0 \\
        \lambda_k \widehat{T}_0^{l_0} & \lambda_k T_{01} \nabla \widehat{T}_0^{l_0} & \nabla T_1^{l_1} & 0 & 0 & \dots & 0 & 0
        \end{pmatrix},
    \]
    where blocks $J_i$ are $(- \widehat{T}_i^{l_i}, -T_{i0} \nabla \widehat{T}_i^{l_i})$.
    
    As usual, we find the intersection
    \[
    \mathcal{L}_{f_k} \cap \VV(f_k) \subseteq \VV(\lambda_k T_{01} \widehat{T}_0^{l_0} + T_1^{l_1}, \widehat{T}_0^{l_0} \widehat{T}_2^{l_2} \dots \widehat{T}_k^{l_k}),
    \]
    which tells us that for its points at least one of the monomials $\widehat{T}_0^1, \widehat{T}_2^1, \dots, \widehat{T}_k^1$ should vanish. If it is $\widehat{T}_i^1$ for $i \geq 2$ which vanishes then it implies $\nabla \widehat{T}_i^{l_i} = 0$ since $\hat{l}_i$ does not contain $1$. It also implies $T_i^{l_i} = \lambda_i T_0^{l_0} + T_1^{l_1} = 0$ and therefore $(\lambda_i - \lambda_k) T_0^{l_0} = 0$ and $T_1^{l_1} = 0$. Thus we have linear dependence of rows $i - 1$ and $k - 1$. If $\widehat{T}_0^1 = 0$ then it follows that $\widehat{T}_1^1 = 0$ and the last rows of $J$ vanishes. Bringing everything together, we obtain that $\rk J < k - 1$ and $\mathcal{R}_{f_k} = \emptyset$.

    Consider $V_4$. We have $X^{(k + 1)} = \Susp(X^{(k)}, f_k, l_k)$ with weights $l_k = (1, \hat{l}_k)$ and a function $f_k = \lambda_k T_{01}^2 \widehat{T}_0^{2m_0} - T_{11}^2 \widehat{T}_1^{2m_1}$ of flexible $X^{(k)}$. This function is a local slice inherited through a sequence of suspensions from $X^{(1)} = \Affine^{n_0 + n_1}$ of some LNDs $\delta_{+, -}$. Since it is too cumbersome to write down this LNDs we only present values $\delta_{+, -} f$. In the same manner we could have restrict ourselves to presenting only $\delta f$ in case of $V_3$ above.
    \[
    \delta_{+, -} f_k = \widehat{T}_2^{l_2} \dots \widehat{T}_k^{l_k} \left(\widehat{T}_1^{m_1} \frac{\partial}{\partial T_{01}} \pm \sqrt{\lambda_2} \widehat{T}_0^{m_0} \frac{\partial}{\partial T_{11}}\right).
    \]
    It is enough for our further analysis which repeats the proof of flexibility of $V_3$.

    Jacobian matrix for $\operatorname{Reg}_{X^{(k)}} \VV(f_k)$ is 
    \[
    J = \begin{pmatrix}
        \lambda_2 \nabla T_0^{2 m_0} & - \nabla T_1^{2 m_1} & J_2 & 0 & \dots & 0 & 0\\
        \lambda_3 \nabla T_0^{2 m_0} & - \nabla T_1^{2 m_1} & 0 & J_3 & \dots & 0 & 0\\
        \dots & \dots & \dots & \dots & \dots & \dots & \dots \\
        \lambda_{k - 1} \nabla T_0^{2 m_0} & - \nabla T_1^{2 m_1} & 0 & 0 & \dots & J_{k - 1} & 0 \\
        \lambda_k \nabla T_0^{2 m_0} & - \nabla T_1^{2 m_1} & 0 & 0 & \dots & 0 & 0
        \end{pmatrix},
    \]
    where definition of blocks $J_i$ remains the same. Calculation of the intersection gives us the following
    \[
    \mathcal{L}_{f_k} \cap \VV(f_k) \subseteq \VV(f_k, \delta_{+} f_k + \delta_{-} f_k, \delta_{+} f_k - \delta_{-} f_k) =
    \]
    \[
    = \VV(\lambda_i T_{01}^2 \widehat{T}_0^{2m_0} - T_{11}^2 \widehat{T}_1^{2m_1},  T_{01} \widehat{T}_0^{2m_0} \widehat{T}_1^{m_1} \widehat{T}_2^{l_2} \dots \widehat{T}_k^{l_k}, \widehat{T}_0^{m_0} T_{11} \widehat{T}_1^{2m_1} \widehat{T}_2^{l_2} \dots \widehat{T}_k^{l_k}).
    \]
    If $\widehat{T}_0^1 = 0$ then $\widehat{T}_1^1 = 0$ and first two columns of $J$ vanish. If $\widehat{T}_i^1 = 0$ for some $i \geq 2$ then it follows that the block $J_i = 0$.
\end{proof}

\end{document}